\documentclass[11pt,reqno]{amsart}

\usepackage[T1]{fontenc}
\usepackage[utf8]{inputenc}
\usepackage{lmodern}
\usepackage{amsmath,amssymb,amsthm,mathtools,mathrsfs}
\usepackage{bm}
\usepackage{enumitem}
\usepackage{microtype}
\usepackage{hyperref}
\usepackage{xcolor}
\usepackage[a4paper,margin=31mm]{geometry}

\hypersetup{
  colorlinks=true,
  linkcolor=blue!45!black,
  citecolor=blue!45!black,
  urlcolor=blue!55!black,
  pdftitle={Boundary Stability for Hyperbolic Harmonic Functions and Estimates for Green Potentials},
  pdfauthor={Suling Tan and Hong-Ping Li}
}

\newtheorem{theorem}{Theorem}[section]
\newtheorem{proposition}[theorem]{Proposition}
\newtheorem{lemma}[theorem]{Lemma}
\newtheorem{corollary}[theorem]{Corollary}

\theoremstyle{definition}

\makeatletter
\@namedef{subjclassname@2020}{\textup{2020} Mathematics Subject Classification}

\makeatother

\newcommand{\Bn}{\mathbb B^n}
\newcommand{\Sn}{\mathbb S^{n-1}}
\newcommand{\Bm}{\mathbb B^m}
\newcommand{\R}{\mathbb R}

\newcommand{\dd}{\,\mathrm d}
\newcommand{\eps}{\varepsilon}
\newcommand{\cS}{\mathscr S}
\newcommand{\Ph}{P_h}
\newcommand{\Gh}{G_h}
\newcommand{\Dh}{\Delta_h}

\newcommand{\norm}[1]{\left\lVert #1\right\rVert}

\newcommand{\innerp}[2]{\left\langle #1,#2\right\rangle}
\newcommand{\sech}{\operatorname{sech}}

\title[{Boundary stability and Green potentials}]
{{Boundary Stability for Hyperbolic Harmonic Functions
and Estimates for Green Potentials}}

\author{Suling Tan}
\address{Suling Tan, School of Mathematical Sciences, Huaqiao
University,\newline Xiamen-361021, China.}
\email{sltan@hqu.edu.cn}

\author{Hong-Ping Li}
\address{Hong-Ping Li, School of Mathematical Sciences, Huaqiao
University,\newline Quanzhou-362021, China.}
\email{lhp306@hqu.edu.cn}

\begin{document}
\setlength{\emergencystretch}{2em}
\addtolength{\abovedisplayskip}{-0.5pt}
\addtolength{\belowdisplayskip}{-0.5pt}

\begin{abstract}
The main purpose of this paper is to study the stability
of a sharp gradient estimate for hyperbolic harmonic functions
$h:\mathbb B^n\to(-1,1)$, where $n\geq3$.
First, a boundary $L^1$ stability estimate is established with the best possible constant and exponent for each prescribed value at the origin. Then, the extremal functions for the gradient estimate are characterized in terms of the signed hyperbolic distance to totally geodesic hyperplanes.
Finally, sharp differential and Lipschitz estimates with
respect to the hyperbolic metric are obtained for
vector-valued Green potentials. For solutions of the
hyperbolic Poisson equation with prescribed value at
the origin, we also establish a sharp gradient estimate
and a stability estimate involving both the boundary
data and the source term.
\end{abstract}

\maketitle
\enlargethispage{2pt}

\section{Introduction and main results}
Let $\mathbb D=\{z\in\mathbb C:|z|<1\}$ be the unit disk.
For $z,w\in\mathbb D$, the Poincar\'e distance is defined by
\begin{equation}\label{eq:poincare-distance}
 d_{\mathbb D}(z,w)
 =
 \inf_{\gamma}\int_0^1
 \frac{2|\gamma'(t)|}{1-|\gamma(t)|^2}\dd t,
\end{equation}
where the infimum is taken over all piecewise $C^1$
curves $\gamma:[0,1]\to\mathbb D$ satisfying
$\gamma(0)=z$ and $\gamma(1)=w$.
The classical Schwarz--Pick lemma
(see, e.g., \cite[p.~18]{BeardonMinda})
states that every holomorphic mapping
$f:\mathbb D\to\mathbb D$ satisfies
\[
\frac{|f'(z)|}{1-|f(z)|^2}
\le \frac{1}{1-|z|^2},
\qquad z\in\mathbb D.
\]
Consequently, every such mapping is nonexpanding
with respect to the Poincar\'e distance.
For harmonic mappings $f:\mathbb D\to\mathbb D$, Colonna
obtained the sharp estimate
\[
 (1-|z|^2)\|Df(z)\|
 \leq \frac{4}{\pi},
 \qquad z\in\mathbb D,
\]
where $\|Df(z)\|$ denotes the Euclidean operator norm of the
real differential of $f$
(see \cite[Theorems~3 and~4]{Colonna1989}).

Harmonic Schwarz lemmas can also be expressed as distance
inequalities. Markovi\'c proved that positive harmonic functions
on the upper half-plane are nonexpanding with respect to the
hyperbolic metrics of the upper half-plane and the positive
real axis, respectively
(see \cite[Theorem~1.1]{Markovic2015}).
Mateljevi\'c used the strip method to obtain a sharp
gradient estimate for real-valued harmonic functions
taking values in $(-1,1)$
(see \cite[Proposition~2.4]{Mateljevic2018}).
He also introduced a harmonic density on the unit disk
and established a corresponding distance inequality
for harmonic self-mappings of the disk
(see \cite[Eq.~(2.20) and Theorem~12]{Mateljevic2018}).

Throughout the paper, we assume that $n\ge3$.
We consider real-valued hyperbolic harmonic functions
$h:\mathbb B^n\to(-1,1)$.
Suppose that $h(0)$ is prescribed. If $|\nabla h(0)|$ is close
to its sharp upper bound, how close are the boundary values of
$h$ to those of an extremal function?
To state our results, we first recall some definitions and basic facts.

Let
$\Bn=\{x\in\R^n:|x|<1\}$ be the open unit ball and let
$\Sn=\partial\Bn=\{\xi\in\R^n:|\xi|=1\}$ be the unit sphere.
We use the following normalization of the hyperbolic
Laplacian on $\Bn$
(see \cite[Section~3.1]{Stoll2016}):
\begin{equation}\label{eq:hyperbolic-laplacian-intro}
 \Dh u(x)
 =(1-|x|^2)^2\Delta u(x)
 +2(n-2)(1-|x|^2)\langle x,\nabla u(x)\rangle,
 \qquad x\in\Bn,
\end{equation}
where $\Delta$ and $\nabla$ denote the Euclidean Laplacian
and gradient, respectively, and $\langle\cdot,\cdot\rangle$
denotes the Euclidean inner product.
For a positive integer $m$, a mapping
$H=(H_1,\ldots,H_m)\in C^2(\Bn,\R^m)$
is called hyperbolic harmonic if $\Dh H_j=0$
in $\Bn$ for every $j=1,\ldots,m$.
When $m=1$, we call $H$ a hyperbolic harmonic function.
For $a\in\Bn$, define
\begin{equation}\label{eq:mobius}
 \phi_a(x)
 =
 \frac{|x-a|^2a-(1-|a|^2)(x-a)}
      {1-2\langle a,x\rangle+|a|^2|x|^2},
 \qquad x\in\Bn.
\end{equation}
The map $\phi_a$ is an involutive M\"obius automorphism
of $\Bn$ interchanging $0$ and $a$.
The operator $\Dh$ is invariant under these automorphisms
and under orthogonal changes of coordinates.
Its hyperbolic Poisson kernel is
\begin{equation}\label{eq:poisson-kernel-intro}
 \Ph(x,\xi)
 =\left(\frac{1-|x|^2}{|x-\xi|^2}\right)^{n-1},
 \qquad x\in\Bn,\quad \xi\in\Sn.
\end{equation}
We verify the invariance and the kernel identities used here in
Section~\ref{sec:preliminaries}. Given $f\in L^1(\Sn)$, define
\[
 \Ph[f](x)
 =\int_{\Sn}\Ph(x,\xi)f(\xi)\dd\sigma(\xi),
 \qquad x\in\Bn,
\]
where $\sigma$ is surface measure normalized by $\sigma(\Sn)=1$.
Every bounded real-valued hyperbolic harmonic function
$u$ on $\Bn$ has a unique boundary function
$f\in L^\infty(\Sn)$ such that $u=\Ph[f]$ and
$\|u\|_{L^\infty(\Bn)}=\|f\|_{L^\infty(\Sn)}$
(see \cite[Theorems~7.1.1(c) and~5.3.6(b)]{Stoll2016}).
Let $d_h$ denote the hyperbolic distance on $\Bn$
with length element $2|\dd x|/(1-|x|^2)$
(see \cite[Section~2.2]{Stoll2016}).

Burgeth obtained sharp upper and lower bounds for harmonic
and hyperbolic harmonic functions $h$ with $|h|<1$ and
prescribed $h(0)$. He characterized the extremal functions
in terms of spherical caps
(see \cite[Theorem~1]{Burgeth1992}).
Khalfallah, Mateljevi\'c, and Mhamdi applied this method
to generalized Poisson integrals on the unit ball
and obtained sharp function-value estimates
(see \cite[Theorem~1 and Corollary~1.1]
{KhalfallahMateljevicMhamdi2021}).

For a hyperbolic harmonic function $h:\Bn\to(-1,1)$,
put $u=(1+h)/2$. Then $0<u<1$. With the above length
element, \cite[Corollary~1]{Borbely2000} gives
\[
 \frac{(1-|x|^2)|\nabla u(x)|}{2u(x)(1-u(x))}\leq n-1.
\]
Substituting $u=(1+h)/2$ gives the following inequality,
also obtained by Khalfallah, Mateljevi\'c, and
Purti\'c \cite[Theorem~2.6]{KhalfallahMateljevicPurtic2022}
\begin{equation}\label{eq:known-gradient-bound}
  (1-|x|^2)|\nabla h(x)|
  \le (n-1)\bigl(1-|h(x)|^2\bigr),
  \qquad x\in\Bn .
\end{equation}
Equality in \eqref{eq:known-gradient-bound} can occur
when $n=3$, whereas the inequality is strict for $n\ge4$
(see \cite[Remark~2.3(i), Corollary~2, and
Theorem~2.6]{KhalfallahMateljevicPurtic2022}).
The sharp bound for $|\nabla h(0)|$ with prescribed
$h(0)$, together with the corresponding spherical-cap
extremals, is given in
\cite[Corollary~1.2]{KhalfallahMateljevicMhamdi2021}.
By M\"obius invariance, this estimate extends to every
point of $\Bn$, as recalled in
Proposition~\ref{prop:sharp-pointwise}.
We also ask how large a continuous density
$\lambda:(-1,1)\to(0,\infty)$ can be if every such $h$ satisfies
\[
 \left|\int_{h(x)}^{h(y)}\lambda(t)\dd t\right|\leq d_h(x,y),
 \qquad x,y\in\Bn.
\]
We shall determine the largest such density
in Section~\ref{sec:metric-vector}.

We now introduce the spherical-cap profile and state
our main results. Let $n\geq3$ and define
\begin{equation}\label{eq:kappa-def}
 \kappa_n
 =\frac{|\mathbb S^{n-2}|}{|\mathbb S^{n-1}|}
 =\frac{\Gamma(n/2)}
        {\sqrt{\pi}\,\Gamma((n-1)/2)}.
\end{equation}
For $e\in\Sn$ and $0\leq\gamma\leq\pi$, the spherical cap
centered at $e$ with angular radius $\gamma$ is
\begin{equation}\label{eq:spherical-cap-def}
 C(e,\gamma)
 =\{\xi\in\Sn:\innerp{\xi}{e}>\cos\gamma\}.
\end{equation}
By spherical coordinates, its normalized area is
\begin{equation}\label{eq:cap-area-function}
 A_n(\gamma):=\sigma\bigl(C(e,\gamma)\bigr)
 =\kappa_n\int_0^\gamma(\sin\theta)^{n-2}\dd\theta.
\end{equation}
Since
\[
A_n'(\gamma)=\kappa_n(\sin\gamma)^{n-2}>0
\quad (0<\gamma<\pi),
\]
and, by the spherical-coordinate formula,
\[
A_n(0)=0,
\qquad
A_n(\pi)
 =\frac{|\mathbb S^{n-2}|}{|\mathbb S^{n-1}|}
  \int_0^\pi(\sin\theta)^{n-2}\,d\theta
 =1,
\]
the function $A_n$ is a strictly increasing homeomorphism from
$[0,\pi]$ onto $[0,1]$.

Each $a\in[-1,1]$ determines a unique number
$\gamma_n(a)\in[0,\pi]$ such that
\begin{equation}\label{eq:gamma-def}
 A_n(\gamma_n(a))=\frac{1+a}{2}.
\end{equation}
The spherical-cap profile
$\cS_n:[-1,1]\to[0,\infty)$ is defined by
\begin{equation}\label{eq:profile-def}
 \cS_n(a)
 =4\kappa_n\bigl(\sin\gamma_n(a)\bigr)^{n-1},
 \qquad -1\leq a\leq1.
\end{equation}
By \cite[Corollary~1.2]{KhalfallahMateljevicMhamdi2021},
every real-valued hyperbolic harmonic function
$h:\Bn\to(-1,1)$ with $h(0)=a\in(-1,1)$ satisfies
the sharp estimate $|\nabla h(0)|\leq\cS_n(a)$.
The Poisson extension $h=\Ph[F_{a,e}]$ satisfies
$h(0)=a$ and $|\nabla h(0)|=\cS_n(a)$,
where $a\in(-1,1)$, $e\in\Sn$, and
$F_{a,e}$ is defined by
\begin{equation}\label{eq:cap-sign}
 F_{a,e}(\xi)
 =
 \begin{cases}
  1, & \innerp{\xi}{e}>\cos\gamma_n(a),\\
  -1, & \innerp{\xi}{e}\leq\cos\gamma_n(a),
 \end{cases}
 \qquad \xi\in\Sn.
\end{equation}

In the following theorem, we estimate
$\|f-F_{a,e}\|_{L^1(\Sn)}$ in terms of
$\cS_n(a)-|\nabla h(0)|$, where $h=\Ph[f]$ and $h(0)=a$.

\begin{theorem}\label{thm:full-boundary-stability}
Suppose that $h=\Ph[f]$ is real-valued, where
$f\in L^\infty(\Sn)$ and $\|f\|_\infty\leq1$.
If $h(0)=a\in(-1,1)$ and $\nabla h(0)\neq0$, let
\[
 e=\frac{\nabla h(0)}{|\nabla h(0)|},\qquad
 m=\|f-F_{a,e}\|_{L^1(\Sn)},\qquad
 D=\cS_n(a)-|\nabla h(0)|.
\]
Then $0\leq m\leq2(1-|a|)$ and
\begin{align}
 D &\geq 2\cS_n(a)-\cS_n(a+m/2)-\cS_n(a-m/2)
 \label{eq:full-boundary-stability}\\
   &\geq C_n(a)m^2,
 \label{eq:quadratic-stability}
\end{align}
where
\[
 C_n(a)=\frac{n-1}{4\kappa_n(\sin\gamma_n(a))^{n-3}}.
\]
Equality holds in \eqref{eq:full-boundary-stability}
if and only if
\begin{equation}\label{eq:band-equality}
 f=F_{a+m/2,e}+F_{a-m/2,e}-F_{a,e}
 \quad\text{almost everywhere on }\Sn,
\end{equation}
where $F_{1,e}=1$ and $F_{-1,e}=-1$ almost everywhere.
Equality holds in \eqref{eq:quadratic-stability}
if and only if $n=3$ or $m=0$.

Moreover, for each fixed $a\in(-1,1)$, the inequality
$D\geq C_n(a)m^2$ is sharp with respect to both the
constant $C_n(a)$ and the exponent $2$.
\end{theorem}

Inequality \eqref{eq:full-boundary-stability} also follows
from Lemou's rearrangement inequality
(see \cite[Eq.~(2.15)]{Lemou2016}).
We give a direct proof and characterize the case of equality.
Mazari and Ruiz-Balet
\cite[Proposition~26]{MazariRuizBalet2022}
obtained an estimate analogous to $D\geq C_n(a)m^2$
for weighted integrals on bounded Euclidean domains.

We next consider vector-valued hyperbolic Green potentials.
Let $m$ be a positive integer and let
$\Bm=\{z\in\R^m:|z|<1\}$.
The differential of a mapping $H\in C^1(\Bn,\R^m)$
at $x\in\Bn$ is denoted by $DH(x)$, and its operator
norm is given by
\[
 \|DH(x)\|
 =\sup_{\substack{v\in\R^n\\|v|=1}}|DH(x)v|.
\]

We also consider the hyperbolic Poisson equation
$\Dh u=\psi$ in $\Bn$, where
$\psi:\Bn\to\R$ is continuous.
Chen, Huang, Rasila, and Wang obtained a Poisson--Green
representation for solutions of the vector-valued equation
(see \cite[Theorem~1.1]{ChenHuangRasilaWang2018}).
For $\psi\in C(\Bn,\R^n)$ satisfying $|\psi(y)|\leq M(1-|y|^2)$
in $\Bn$ with $M>0$, they proved the Euclidean Lipschitz continuity
of solutions with Lipschitz boundary data and of Green potentials
(see \cite[Theorems~1.2 and~1.4]{ChenHuangRasilaWang2018},
respectively). Under the same assumption on $\psi$,
Mateljevi\'c and Mutavd\v zi\'c also obtained
uniform bounds for the partial derivatives of
hyperbolic Green potentials
(see \cite[Proposition~4.5]{MateljevicMutavdzic2024}).

Following \cite[Eq.~(2.19)]{ChenHuangRasilaWang2018},
we define the hyperbolic Green kernel by
\begin{equation}\label{eq:green-kernel}
 \Gh(x,y)=\frac1n\int_{|\phi_x(y)|}^1
 \frac{(1-t^2)^{n-2}}{t^{n-1}}\dd t,
 \qquad x,y\in\Bn,\quad x\neq y,
\end{equation}
where $\phi_x$ is the M\"obius automorphism
defined by \eqref{eq:mobius}.
For a measurable function $\psi:\Bn\to\R^m$,
its hyperbolic Green potential is defined by
\begin{equation}\label{eq:green-potential-def}
 \Gh[\psi](x)
 =\int_{\Bn}\Gh(x,y)\psi(y)\dd\tau(y),
 \qquad x\in\Bn,
\end{equation}
whenever the integral converges absolutely, where
\[
 \dd\tau(y)
 =\frac{n}{|\Sn|}
  \frac{\dd y}{(1-|y|^2)^n}.
\]
Put $b_n=2\kappa_n/(n-1)$, where $\kappa_n$ is defined by
\eqref{eq:kappa-def}.

\begin{theorem}\label{thm:green-bloch}
Suppose that $n\geq3$ and $m\geq1$ are integers
and that $\psi\in C(\Bn,\R^m)$ satisfies
\begin{equation}\label{eq:source-decay}
 |\psi(y)|\leq M(1-|y|^2),
 \qquad y\in\Bn,
\end{equation}
for some $M\geq0$.
Then the following statements hold.
\begin{enumerate}[
 label=\textup{(\arabic*)},
 ref=\thetheorem(\arabic*)
]
\item\label{itm:green-bloch-gradient}
The Green potential $V=\Gh[\psi]$ belongs to
$C^1(\Bn,\R^m)$ and satisfies
\begin{equation}\label{eq:green-pointwise}
 (1-|x|^2)\norm{DV(x)}
 \leq b_n M,
 \qquad x\in\Bn.
\end{equation}

\item\label{itm:green-bloch-distance}
The mapping $V$ satisfies
\begin{equation}\label{eq:green-hyp-lip}
 |V(x)-V(y)|\leq\frac{b_nM}{2}\,d_h(x,y),
 \qquad x,y\in\Bn.
\end{equation}
\end{enumerate}
Moreover, the constants $b_n$ in \eqref{eq:green-pointwise}
and $b_n/2$ in \eqref{eq:green-hyp-lip} are sharp.
\end{theorem}

We next consider $\Dh u=\psi$ with prescribed $u(0)$.
For $M>0$ and $0<r<1$, put
\[
 w(r)=2(n-1)\left(\frac{r}{1-r^2}\right)^{n-1}
 \int_r^1\frac{(1-s^2)^{n-2}}{s^{n-1}}\dd s,\qquad
 A=1+\frac{M}{2(n-1)}\int_0^1w(s)\dd s.
\]
For $|b|<A$ and $e\in\Sn$, let
\[
 \varphi_{b,e}(\xi)=\operatorname{sgn}(\innerp{\xi}{e}-\lambda_b),\quad
 \psi_{b,e}(r\xi)=-M(1-r^2)
 \operatorname{sgn}(\innerp{\xi}{e}-\lambda_bw(r)),
\]
where $\xi\in\Sn$, $\psi_{b,e}(0)=0$ and $\lambda_b$ is uniquely
determined by
\begin{equation}\label{eq:joint-parameter}
 \Ph[\varphi_{b,e}](0)-\Gh[\psi_{b,e}](0)=b.
\end{equation}
With $s_+=\max\{s,0\}$, put
\begin{equation}\label{eq:joint-profile}
 \cS_{n,M}(b)=4\kappa_n(1-\lambda_b^2)_+^{(n-1)/2}
 +b_nM\int_0^1(1-\lambda_b^2w(r)^2)_+^{(n-1)/2}\dd r,
\end{equation}
and let $\cS_{n,M}(\pm A)=0$.

\begin{theorem}\label{thm:joint}
Suppose that $\psi\in C(\Bn,\R)$ satisfies
\eqref{eq:source-decay} with $M>0$ and that
$u\in C^2(\Bn,\R)$ is a solution of $\Dh u=\psi$ of the form
\begin{equation}\label{eq:inhom-representation}
 u=\Ph[\varphi]-\Gh[\psi],\qquad
 \varphi\in L^\infty(\Sn,\R),\quad \|\varphi\|_\infty\leq1.
\end{equation}
If $u(0)=a\in(-1,1)$, then
\begin{equation}\label{eq:joint-gradient}
 |\nabla u(0)|<\cS_{n,M}(a).
\end{equation}
Choose $e\in\Sn$ so that $\innerp{\nabla u(0)}{e}=|\nabla u(0)|$
and put
\[
 m=\|\varphi-\varphi_{a,e}\|_{L^1(\Sn)}
   +\Gh[|\psi-\psi_{a,e}|](0),\qquad
 D=\cS_{n,M}(a)-|\nabla u(0)|.
\]
Then $0<m\leq2(A-|a|)$ and
\begin{align}
 D&>2\cS_{n,M}(a)-\cS_{n,M}(a+m/2)-\cS_{n,M}(a-m/2)
 \label{eq:joint-difference}\\
 &\geq C_{n,M}(a)m^2,\label{eq:joint-quadratic}
\end{align}
where $C_{n,M}(a)=-\cS_{n,M}''(a)/4$.
Equality holds in \eqref{eq:joint-quadratic}
if and only if $n=3$ and $\lvert a\rvert+m/2\leq1+M/6$.

For each fixed $a$, \eqref{eq:joint-gradient} is sharp,
as are the constant and the exponent in $D\geq C_{n,M}(a)m^2$.
For $0<t\leq A-|a|$, the value $m=2t$ occurs
if and only if
\begin{equation}\label{eq:joint-admissible}
 \cS_{n,M}(a+t)+\cS_{n,M}(a-t)>\cS_{n,M}(a).
\end{equation}
In this case, the right-hand side of \eqref{eq:joint-difference}
is the infimum of $D$ for the given $a$ and $m$.
\end{theorem}

In particular, $\cS_{3,M}(a)=2+M/2-12a^2/(6+M)$ and
$C_{3,M}(a)=6/(6+M)$.

After the preliminaries in Section~\ref{sec:preliminaries},
we prove Theorem~\ref{thm:full-boundary-stability} in
Section~\ref{sec:global-sharp}. Section~\ref{sec:metric-vector}
deals with extremal functions and Schwarz--Pick type inequalities,
and Section~\ref{sec:green-estimate} contains the proofs of
Theorems~\ref{thm:green-bloch} and~\ref{thm:joint}.

\section{Preliminaries}\label{sec:preliminaries}

\subsection{M\"obius automorphisms and hyperbolic geometry}
\label{subsec:mobius-hyperbolic-geometry}
For $x\in\Bn$ and $y\in\overline{\Bn}$, let $[x,y]>0$
be defined by
\begin{equation}\label{eq:bracket-def}
 [x,y]^2
 =1-2\innerp{x}{y}+|x|^2|y|^2
 =|x-y|^2+(1-|x|^2)(1-|y|^2).
\end{equation}
For basic properties of M\"obius transformations,
see \cite[p.~25]{Ahlfors1981}.

Suppose that $a\in\Bn\setminus\{0\}$, and let
\[
 c_a=\frac{a}{|a|^2},\qquad
 R_a=\frac{\sqrt{1-|a|^2}}{|a|},\qquad
 Q_av=2\frac{\innerp{v}{a}}{|a|^2}a-v,
 \quad v\in\R^n.
\]
For $x\in\Bn$, the definitions give
\[
 |x-c_a|^2=\frac{[a,x]^2}{|a|^2},
 \qquad Q_ac_a=c_a.
\]
Hence, by \eqref{eq:mobius},
\begin{align*}
 Q_a\left(c_a+R_a^2\frac{x-c_a}{|x-c_a|^2}\right)
 &=
 \frac{(1+|x|^2-2\innerp{x}{a})a
       -(1-|a|^2)x}{[a,x]^2}\\
 &=
 \frac{|x-a|^2a-(1-|a|^2)(x-a)}{[a,x]^2}\\
 &=\phi_a(x).
\end{align*}
When $a=0$, $\phi_0(x)=-x$.

It follows from \eqref{eq:mobius} and
\eqref{eq:bracket-def} that, for $a,x\in\Bn$,
\begin{align}
 |\phi_a(x)|
 &=\frac{|x-a|}{[a,x]},
 \label{eq:mobius-modulus}\\
 1-|\phi_a(x)|^2
 &=\frac{(1-|a|^2)(1-|x|^2)}{[a,x]^2}.
 \label{eq:mobius-delta}
\end{align}

For $a\neq0$, differentiation of the inversion representation,
together with the orthogonality of $Q_a$, gives
\[
 |D\phi_a(x)v|
 =\frac{R_a^2}{|x-c_a|^2}|v|
 =\frac{1-|a|^2}{[a,x]^2}|v|,
 \qquad x\in\Bn,\quad v\in\R^n.
\]
For $a=0$, we have
$|D\phi_0(x)v|=|v|$ and $[0,x]=1$.
Consequently,
\begin{equation}\label{eq:mobius-jac}
 J_{\phi_a}(x):=|\det D\phi_a(x)|
 =\frac{(1-|a|^2)^n}{[a,x]^{2n}},
 \qquad a,x\in\Bn.
\end{equation}
For $a,x\in\Bn$, it follows from
\eqref{eq:mobius-modulus},
\eqref{eq:mobius-delta}, and
$\phi_a\circ\phi_a=\mathrm{id}$ that
\begin{equation}\label{eq:mobius-two}
 |a-\phi_a(x)|
 =\frac{(1-|a|^2)|x|}{[a,x]},
 \qquad
 [a,\phi_a(x)]
 =\frac{1-|a|^2}{[a,x]}.
\end{equation}
Differentiating \eqref{eq:mobius} at $x=0$, we obtain
\begin{equation}\label{eq:mobius-derivatives}
 D\phi_a(0)=-(1-|a|^2)I,
 \qquad a\in\Bn,
\end{equation}
where $I$ is the $n\times n$ identity matrix.

Fix $a\in\Bn$. Since $[a,x]\geq1-|a|>0$
for $x\in\overline{\Bn}$, formula \eqref{eq:mobius}
extends $\phi_a$ continuously to $\overline{\Bn}$.
A direct calculation gives
\begin{equation}\label{eq:mobius-distance-identity}
 |\phi_a(x)-\phi_a(y)|
 =\frac{(1-|a|^2)|x-y|}{[a,x][a,y]},
 \qquad x,y\in\overline{\Bn}.
\end{equation}

The conformal factor of $\phi_a$ gives the boundary Jacobian
\[
 J_{\Sn}\phi_a(\xi)
 =\left(\frac{1-|a|^2}{[a,\xi]^2}\right)^{n-1}
 =\Ph(a,\xi),
 \qquad a\in\Bn,\quad \xi\in\Sn,
\]
where the last equality follows from
\eqref{eq:poisson-kernel-intro} and $[a,\xi]=|a-\xi|$
on $\Sn$. The change of variables $\eta=\phi_a(\xi)$
on $\Sn$ gives
\begin{equation}\label{eq:poisson-normalization}
 \int_{\Sn}\Ph(a,\xi)\dd\sigma(\xi)
 =\int_{\Sn}\dd\sigma(\eta)=1.
\end{equation}
The kernel in \eqref{eq:poisson-kernel-intro} is positive.
Direct computation gives
\[
 \Delta_{h,x}\Ph(x,\xi)=0,
 \qquad x\in\Bn,\quad \xi\in\Sn,
\]
where $\Delta_{h,x}$ acts on the variable $x$.
On compact subballs, all $x$-derivatives of the kernel
are bounded uniformly in $\xi$.
Differentiation under the integral gives
$\Ph[f]\in C^\infty(\Bn)$ and $\Dh\Ph[f]=0$
for $f\in L^1(\Sn)$. Equations \eqref{eq:mobius-delta} and
\eqref{eq:mobius-distance-identity} give
\[
 \Ph(\phi_a(x),\phi_a(\xi))J_{\Sn}\phi_a(\xi)
 =\Ph(x,\xi).
\]
The change of variables $\eta=\phi_a(\xi)$ on $\Sn$ gives
\begin{equation}\label{eq:poisson-covariance}
 \Ph[f]\circ\phi_a=\Ph[f\circ\phi_a].
\end{equation}

Evaluation and differentiation of \eqref{eq:poisson-kernel-intro}
at the origin give $\Ph(0,\xi)=1$ and
$\nabla_x\Ph(0,\xi)=2(n-1)\xi$. Thus, if $h=\Ph[f]$, then
\begin{equation}\label{eq:h-origin}
 h(0)=\int_{\Sn}f(\xi)\dd\sigma(\xi),
 \qquad
 \nabla h(0)=2(n-1)\int_{\Sn}\xi f(\xi)\dd\sigma(\xi).
\end{equation}

Recall that the hyperbolic length element on $\Bn$ is
\begin{equation}\label{eq:hyperbolic-line-element}
 \dd s_h=\frac{2|\dd x|}{1-|x|^2}.
\end{equation}
The conformal factor of $\phi_a$ and
\eqref{eq:mobius-delta} show that $\phi_a$
preserves the hyperbolic length element.
The induced distance is
\begin{equation}\label{eq:hyperbolic-distance}
 d_h(x,y)
 =\log\frac{1+|\phi_x(y)|}{1-|\phi_x(y)|},
 \qquad x,y\in\Bn.
\end{equation}
The radial segment from $0$ to $z\in\Bn$ minimizes
hyperbolic length, since the radial speed is bounded
by the Euclidean speed. Hence
\[
 d_h(0,z)
 =\int_0^{|z|}\frac{2\,\dd t}{1-t^2}
 =\log\frac{1+|z|}{1-|z|}.
\]
Since $\phi_x$ is an isometry and $\phi_x(x)=0$,
we have
\[
 d_h(x,y)=d_h(0,\phi_x(y)),
\]
which proves \eqref{eq:hyperbolic-distance}.

Let $\Delta_{LB}$ denote the Laplace--Beltrami
operator associated with
\eqref{eq:hyperbolic-line-element}.
For $u\in C^2(\Bn)$, we have
\[
 \Delta_{LB}u
 =\frac{(1-|x|^2)^2}{4}\Delta u
  +\frac{n-2}{2}(1-|x|^2)
     \innerp{x}{\nabla u}
 =\frac14\Dh u
\]
(see \cite[Eq.~(30)]{Ahlfors1981}).
Moreover, \cite[Eq.~(28)]{Ahlfors1981}
gives
\begin{equation}\label{eq:mobius-invariance}
 \Dh(u\circ\phi)=(\Dh u)\circ\phi
\end{equation}
for every M\"obius automorphism $\phi$ of $\Bn$.

\subsection{The spherical-cap profile}
Recall the normalized cap area $A_n$ and the cap angle
$\gamma_n(a)$ from \eqref{eq:cap-area-function} and
\eqref{eq:gamma-def}, respectively. For the derivative of $\gamma_n$, see also
\cite[Eq.~(3.13)]{KhalfallahMateljevicPurtic2022}.
We write $f\sim g$ if $f/g\to1$.

\begin{lemma}\label{lem:profile-properties}
For $n\geq3$, the profile $\cS_n$ has the following properties.
\begin{enumerate}[
  label=\textup{(\roman*)},
  ref=\thelemma(\roman*)
]
 \item\label{itm:profile-properties-i}
 $\cS_n$ is even, continuous on $[-1,1]$, positive
 on $(-1,1)$, and strictly concave there.

 \item\label{itm:profile-properties-ii}
 For $-1<a<1$,
 \begin{equation}\label{eq:profile-derivatives}
  \cS_n'(a)=2(n-1)\cos\gamma_n(a),
  \qquad
  \cS_n''(a)=-\frac{n-1}{\kappa_n}
  (\sin\gamma_n(a))^{3-n}.
 \end{equation}

 \item\label{itm:profile-properties-iv}
 The profile satisfies
 \begin{equation}\label{eq:profile-comparison}
  \cS_n(a)\leq(n-1)(1-a^2),
  \qquad -1\leq a\leq1.
 \end{equation}
 The inequality is strict when $n\geq4$ and $-1<a<1$.
 In dimension three,
 \begin{equation}\label{eq:profile-n3}
  \cS_3(a)=2(1-a^2),
  \qquad -1\leq a\leq1.
 \end{equation}
\end{enumerate}
\end{lemma}
\begin{proof}
\textup{(i)} By \eqref{eq:gamma-def},
$\gamma_n(a)=A_n^{-1}((1+a)/2)$ is an increasing homeomorphism
from $[-1,1]$ onto $[0,\pi]$. The substitution
$\theta\mapsto\pi-\theta$ in \eqref{eq:cap-area-function} gives
$A_n(\pi-\gamma)=1-A_n(\gamma)$, so
$\gamma_n(-a)=\pi-\gamma_n(a)$. Thus \eqref{eq:profile-def}
gives evenness, continuity on $[-1,1]$, positivity on $(-1,1)$,
and $\cS_n(\pm1)=0$.

The substitution $t=2A_n(\theta)-1$ gives
\[
 \cS_n(a)
 =4\kappa_n(n-1)\int_0^{\gamma_n(a)}
   \cos\theta\,(\sin\theta)^{n-2}\dd\theta
 =2(n-1)\int_{-1}^a\cos\gamma_n(t)\dd t.
\]
Since $\cos\gamma_n(t)$ is strictly decreasing, the average
of this integrand over $[a,b]$ is greater than its average
over $[b,c]$ whenever $-1<a<b<c<1$. The corresponding secant
slopes satisfy the same inequality, proving strict concavity.

\textup{(ii)} Since $A_n'(\gamma_n(a))>0$ for $-1<a<1$,
the inverse function theorem gives differentiability of $\gamma_n$
on $(-1,1)$. Differentiating \eqref{eq:gamma-def} yields
\begin{equation}\label{eq:gamma-prime}
 \gamma_n'(a)=\frac{1}{2\kappa_n(\sin\gamma_n(a))^{n-2}}.
\end{equation}
By the fundamental theorem of calculus, the integral in
\textup{(i)} gives $\cS_n'(a)=2(n-1)\cos\gamma_n(a)$.
Differentiating once more and using \eqref{eq:gamma-prime}, we obtain
\[
 \cS_n''(a)
 =-2(n-1)\sin\gamma_n(a)\,\gamma_n'(a)
 =-\frac{n-1}{\kappa_n}(\sin\gamma_n(a))^{3-n}.
\]

\textup{(iii)} For $n\geq4$, \cite[Theorem~2.2, Eq.~(2.2)]{KhalfallahMateljevicPurtic2022}
gives
\[
 (\sin\gamma_n(a))^{n-1}\leq\frac{n-1}{4\kappa_n}(1-a^2),
 \qquad -1\leq a\leq1,
\]
with equality only for $a=\pm1$.  Now \eqref{eq:profile-comparison}
follows from \eqref{eq:profile-def}.

For $n=3$, $\kappa_3=1/2$.
By \eqref{eq:cap-area-function} and \eqref{eq:gamma-def},
$1+a=\int_0^{\gamma_3(a)}\sin\theta\,\dd\theta
=1-\cos\gamma_3(a)$.
Thus $\cos\gamma_3(a)=-a$ and, by \eqref{eq:profile-def},
$\cS_3(a)=2\sin^2\gamma_3(a)=2(1-a^2)$
(see also \cite[Remark~2.3(i)]
{KhalfallahMateljevicPurtic2022}).
\end{proof}

\subsection{The spherical-cap estimate and its deficit}\label{sec:main-lemma}
\begin{lemma}\label{lem:cap-rearrangement}
Suppose that $a\in(-1,1)$, $e\in\Sn$, and
$f:\Sn\to[-1,1]$ is measurable with
\begin{equation}\label{eq:cap-mean}
 \int_{\Sn}f\dd\sigma=a.
\end{equation}
Then
\begin{equation}\label{eq:cap-functional}
 \int_{\Sn}\innerp{\xi}{e}f(\xi)\dd\sigma(\xi)
 \leq
 \int_{\Sn}\innerp{\xi}{e}F_{a,e}(\xi)\dd\sigma(\xi),
\end{equation}
where $F_{a,e}$ is defined by \eqref{eq:cap-sign},
with equality if and only if $f=F_{a,e}$ almost everywhere.
Moreover, with $c=\cos\gamma_n(a)$, where
$\gamma_n(a)\in(0,\pi)$ is determined by
\eqref{eq:gamma-def}, we have
\begin{equation}\label{eq:cap-deficit}
\begin{aligned}
\int_{\Sn}\innerp{\xi}{e}
 \bigl(F_{a,e}(\xi)-f(\xi)\bigr)\dd\sigma(\xi)
=
 \int_{\Sn}|\innerp{\xi}{e}-c|\,
 |F_{a,e}(\xi)-f(\xi)|\dd\sigma(\xi).
\end{aligned}
\end{equation}
\end{lemma}

\begin{proof}
Let
\[
 E=\{\xi\in\Sn:\innerp{\xi}{e}>c\}.
\]
By \eqref{eq:cap-area-function} and \eqref{eq:gamma-def},
\[
 \sigma(E)=A_n(\gamma_n(a))=\frac{1+a}{2}.
\]
By \eqref{eq:cap-sign}, $F_{a,e}=1$ on $E$ and
$F_{a,e}=-1$ on $E^c$, where $E^c=\Sn\setminus E$. Hence
\[
 \int_{\Sn}F_{a,e}\dd\sigma
 =\sigma(E)-\sigma(E^c)
 =2\sigma(E)-1=a.
\]
Together with \eqref{eq:cap-mean}, this gives
\begin{equation}\label{eq:cap-balance}
 \int_{\Sn}\bigl(F_{a,e}-f\bigr)\dd\sigma
 =a-a=0.
\end{equation}
By \eqref{eq:cap-balance},
\[
 \int_{\Sn}\innerp{\xi}{e}(F_{a,e}-f)\dd\sigma
 =
 \int_{\Sn}(\innerp{\xi}{e}-c)(F_{a,e}-f)\dd\sigma.
\]
Since $-1\leq f\leq1$, \eqref{eq:cap-sign} gives
$F_{a,e}-f\geq0$ on $E$ and
$F_{a,e}-f\leq0$ on $E^c$.
Together with the definition of $E$, this yields
\[
 (\innerp{\xi}{e}-c)(F_{a,e}-f)
 =
 |\innerp{\xi}{e}-c|\,|F_{a,e}-f|
 \geq0.
\]
This proves \eqref{eq:cap-deficit} and
\eqref{eq:cap-functional}.

Since $c\in(-1,1)$, we have
$|\innerp{\xi}{e}-c|>0$ for
$\sigma$-almost every $\xi\in\Sn$.
Hence \eqref{eq:cap-deficit} implies that equality in
\eqref{eq:cap-functional} holds if and only if
$f=F_{a,e}$ almost everywhere.
\end{proof}

We characterize the case of equality in the sharp
gradient estimate at the origin obtained in
\cite[Corollary~1.2]{KhalfallahMateljevicMhamdi2021}
and establish the identity \eqref{eq:origin-deficit}.

\begin{proposition}\label{prop:origin-sharp}
Suppose that $f\in L^\infty(\Sn,\R)$,
$\|f\|_\infty\leq1$, and $h=\Ph[f]$ satisfies
$h(0)=a\in(-1,1)$. Then
\[
 |\nabla h(0)|\leq\cS_n(a).
\]
Equality holds if and only if $f=F_{a,e}$ almost everywhere
for some $e\in\Sn$, where $F_{a,e}$ is defined by \eqref{eq:cap-sign}.

If $\nabla h(0)\neq0$, put
$e=\nabla h(0)/|\nabla h(0)|$. Then
\begin{equation}\label{eq:origin-deficit}
\begin{aligned}
 \cS_n(a)-|\nabla h(0)|
 =2(n-1)\int_{\Sn}
 |\innerp{\xi}{e}-\cos\gamma_n(a)|
\times
 |F_{a,e}(\xi)-f(\xi)|\dd\sigma(\xi).
\end{aligned}
\end{equation}
\end{proposition}

\begin{proof}
If $\nabla h(0)=0$, the estimate is strict because $a\in(-1,1)$ and
$\cS_n(a)>0$. Otherwise let
$e=\nabla h(0)/|\nabla h(0)|$. In view of \eqref{eq:h-origin} and the choice of $e$, we have
\begin{equation}\label{eq:origin-gradient-direction}
 |\nabla h(0)|
 =\innerp{\nabla h(0)}{e}
 =2(n-1)\int_{\Sn}\innerp{\xi}{e}f(\xi)\dd\sigma(\xi).
\end{equation}
By \eqref{eq:cap-functional} in
Lemma~\ref{lem:cap-rearrangement},
\[
 |\nabla h(0)|
 \leq 2(n-1)\int_{\Sn}
 \innerp{\xi}{e}F_{a,e}(\xi)\dd\sigma(\xi).
\]
It follows from \eqref{eq:spherical-cap-def} and
\eqref{eq:cap-area-function} that
\[
 \sigma\{\xi\in\Sn:\arccos\innerp{\xi}{e}<t\}
 =A_n(t),
 \qquad 0\leq t\leq\pi.
\]
Since $A_n'(\theta)=\kappa_n(\sin\theta)^{n-2}$,
integration with respect to the angle gives
\begin{align*}
 \int_{C(e,\gamma_n(a))}
 \innerp{\xi}{e}\dd\sigma(\xi)
 &=\int_0^{\gamma_n(a)}
 \cos\theta\,A_n'(\theta)\dd\theta\\
 &=\kappa_n\int_0^{\gamma_n(a)}
 \cos\theta(\sin\theta)^{n-2}\dd\theta\\
 &=\frac{\kappa_n}{n-1}
 \bigl(\sin\gamma_n(a)\bigr)^{n-1}.
\end{align*}
On the whole sphere, $0\leq\theta\leq\pi$, so
\[
 \int_{\Sn}\innerp{\xi}{e}\dd\sigma(\xi)
 =\kappa_n\int_0^\pi\cos\theta(\sin\theta)^{n-2}\dd\theta
 =\frac{\kappa_n}{n-1}\bigl[(\sin\theta)^{n-1}\bigr]_0^\pi=0.
\]
Thus, by \eqref{eq:cap-sign} and \eqref{eq:profile-def},
\begin{align}
 2(n-1)\int_{\Sn}\innerp{\xi}{e}F_{a,e}(\xi)\dd\sigma(\xi)
 &=4(n-1)\int_{C(e,\gamma_n(a))}
   \innerp{\xi}{e}\dd\sigma(\xi) \notag\\
 &=4\kappa_n\bigl(\sin\gamma_n(a)\bigr)^{n-1}
 =\cS_n(a). \label{eq:cap-moment}
\end{align}
Multiplying \eqref{eq:cap-deficit} by $2(n-1)$ and using
\eqref{eq:origin-gradient-direction} together with the preceding
identity for $\cS_n(a)$ yields \eqref{eq:origin-deficit}.

The right-hand side of \eqref{eq:origin-deficit} is nonnegative,
so $|\nabla h(0)|\leq\cS_n(a)$. If $|\nabla h(0)|=\cS_n(a)$, then
\eqref{eq:origin-gradient-direction} and \eqref{eq:cap-moment}
imply equality in \eqref{eq:cap-functional}.
Hence $f=F_{a,e}$ almost everywhere by Lemma~\ref{lem:cap-rearrangement}.
Conversely, suppose that $f=F_{a,e}$ almost everywhere
for some $e\in\Sn$. It follows from \eqref{eq:cap-moment}, \eqref{eq:h-origin},
and the gradient estimate proved above that
\[
 \cS_n(a)
 =2(n-1)\int_{\Sn}\innerp{\xi}{e}F_{a,e}(\xi)\dd\sigma(\xi)
 =\innerp{\nabla h(0)}{e}
 \leq|\nabla h(0)|\leq\cS_n(a).
\]
Thus $|\nabla h(0)|=\cS_n(a)$, and equality in the
Cauchy--Schwarz inequality yields $\nabla h(0)=\cS_n(a)e$.
\end{proof}

Using the M\"obius automorphism defined by \eqref{eq:mobius},
we extend the gradient estimate and the identity
\eqref{eq:origin-deficit} in Proposition~\ref{prop:origin-sharp}
from the origin to an arbitrary point of $\Bn$.
\begin{proposition}\label{prop:sharp-pointwise}
Let $h=\Ph[f]$, where $f\in L^\infty(\Sn)$ is real-valued
and $\|f\|_\infty\leq1$. Then
\begin{equation}\label{eq:main-sharp}
 (1-|x|^2)|\nabla h(x)|\leq\cS_n(h(x)),\qquad x\in\Bn.
\end{equation}
For each $(x,a)\in\Bn\times(-1,1)$, a function $h$ with $h(x)=a$
attains equality in \eqref{eq:main-sharp} at $x$ if and only if
there exists $e\in\Sn$ such that
\[
 h(y)=\Ph[F_{a,e}](\phi_x(y)),\qquad y\in\Bn,
\]
where $F_{a,e}$ is defined by \eqref{eq:cap-sign} and $\phi_x$
by \eqref{eq:mobius}.

For $x\in\Bn$ with $\nabla h(x)\neq0$, let
$g=h\circ\phi_x$ and $e_x=\nabla g(0)/|\nabla g(0)|$.
Denote by $f_x^*$ the boundary function of $g$. Then
\begin{equation}\label{eq:deficit-global}
\begin{aligned}
 &\cS_n(h(x))-(1-|x|^2)|\nabla h(x)|\\
 &\quad=2(n-1)\int_{\Sn}
 \bigl|\innerp{\xi}{e_x}-\cos\gamma_n(h(x))\bigr|
 \bigl|f_x^*(\xi)-F_{h(x),e_x}(\xi)\bigr|\dd\sigma(\xi).
\end{aligned}
\end{equation}
\end{proposition}

\begin{proof}
If $h\equiv1$ or $h\equiv-1$, then \eqref{eq:main-sharp} is the
identity $0=0$. Otherwise $|h|<1$ in $\Bn$. Indeed, if $|h(x_0)|=1$ for some $x_0\in\Bn$, then the strict
positivity of the Poisson kernel, \eqref{eq:poisson-normalization},
and $\|f\|_\infty\leq1$ imply that $f=h(x_0)$ almost everywhere.
Hence $h\equiv h(x_0)$.
Fix $x\in\Bn$ and set $g=h\circ\phi_x$. Since $\phi_x$ maps $\Bn$
onto itself and $\phi_x(0)=x$, we have $|g|<1$ in $\Bn$ and
$g(0)=h(x)$. Since $f\in L^\infty(\Sn)\subset L^1(\Sn)$, we have $\Dh h=0$,
and \eqref{eq:mobius-invariance} yields $\Dh g=(\Dh h)\circ\phi_x=0$. More explicitly, \eqref{eq:poisson-covariance} gives
$g=\Ph[f\circ\phi_x]$ with $\|f\circ\phi_x\|_\infty\leq1$,
so Proposition~\ref{prop:origin-sharp} applies to $g$. Moreover, \eqref{eq:mobius-derivatives} gives
\begin{equation}\label{eq:gradient-under-phi}
 \nabla g(0)=D\phi_x(0)^T\nabla h(x)
 =-(1-|x|^2)\nabla h(x).
\end{equation}
Applying Proposition~\ref{prop:origin-sharp} to $g$ and using
\eqref{eq:gradient-under-phi}, we obtain \eqref{eq:main-sharp}.

Put $a=h(x)=g(0)\in(-1,1)$. By \eqref{eq:gradient-under-phi},
equality in \eqref{eq:main-sharp} at $x$ is equivalent to
$|\nabla g(0)|=\cS_n(a)$. By Proposition~\ref{prop:origin-sharp},
this holds if and only if $g=\Ph[F_{a,e}]$ for some $e\in\Sn$.
Since $\phi_x$ is an involution, this is equivalent to
\[
 h(y)=\Ph[F_{a,e}](\phi_x(y)),\qquad y\in\Bn.
\]
For any $x\in\Bn$ and $a\in(-1,1)$, each such function satisfies
$h(x)=\Ph[F_{a,e}](0)=a$, since $\phi_x(x)=0$.

Suppose now that $\nabla h(x)\neq0$.
By \eqref{eq:poisson-covariance}, $f_x^*=f\circ\phi_x$
almost everywhere on $\Sn$. Moreover, \eqref{eq:gradient-under-phi}
gives $|\nabla g(0)|=(1-|x|^2)|\nabla h(x)|>0$.
Applying \eqref{eq:origin-deficit} to $g$ yields
\eqref{eq:deficit-global}.
\end{proof}

\section{Boundary \texorpdfstring{$L^1$}{L1} stability}
\label{sec:global-sharp}
We now estimate the $L^1$ distance between $f$ and $F_{a,e}$ on the whole sphere.

\begin{proof}[Proof of Theorem~\ref{thm:full-boundary-stability}]
We first prove \eqref{eq:full-boundary-stability}.
Let $F=F_{a,e}$, $t=m/2$ and
\[
 g_+=\max\{f,F\},\qquad g_-=\min\{f,F\}.
\]
By \eqref{eq:h-origin} and \eqref{eq:cap-balance}, both
$f$ and $F$ have mean $a$. Thus
\[
 \int_{\Sn}g_\pm\dd\sigma
 =\frac12\int_{\Sn}(f+F\pm|f-F|)\dd\sigma
 =a\pm t.
\]
It follows from $-1\leq g_-\leq g_+\leq1$ that
$t\leq\min\{1+a,1-a\}=1-|a|$,
and hence $m\leq2(1-|a|)$.

For either sign with $|a\pm t|<1$,
Lemma~\ref{lem:cap-rearrangement} and
\eqref{eq:cap-moment} give
\[
 2(n-1)\int_{\Sn}\innerp{\xi}{e}g_\pm(\xi)\dd\sigma(\xi)
 \leq\cS_n(a\pm t),
\]
with equality if and only if $g_\pm=F_{a\pm t,e}$
almost everywhere.
If $a+t=1$ or $a-t=-1$, then $g_+=1$ or $g_-=-1$ almost
everywhere, respectively, and both sides are zero for that sign.
By \eqref{eq:origin-gradient-direction},
\eqref{eq:cap-moment} and $g_++g_-=f+F$, we have
\[
\begin{aligned}
 2\cS_n(a)-D
 &=|\nabla h(0)|+\cS_n(a)\\
 &=2(n-1)\int_{\Sn}\innerp{\xi}{e}
   \bigl(g_+(\xi)+g_-(\xi)\bigr)\dd\sigma(\xi)\\
 &\leq\cS_n(a+t)+\cS_n(a-t).
\end{aligned}
\]
This proves \eqref{eq:full-boundary-stability}.
Equality holds if and only if $g_+=F_{a+t,e}$ and
$g_-=F_{a-t,e}$ almost everywhere.
In this case, $f=g_++g_--F$ gives
\eqref{eq:band-equality}.
Conversely, if \eqref{eq:band-equality} holds, then
by \eqref{eq:origin-gradient-direction} and
\eqref{eq:cap-moment}, we have
\[
 |\nabla h(0)|
 =\cS_n(a+t)+\cS_n(a-t)-\cS_n(a).
\]
Thus equality holds in \eqref{eq:full-boundary-stability}.

We next prove \eqref{eq:quadratic-stability}.
By \eqref{eq:profile-def} and \eqref{eq:profile-derivatives},
\[
 Q(s):=-\cS_n''(s)=\frac{n-1}{\kappa_n}
 \left(\frac{\cS_n(s)}{4\kappa_n}\right)^{-(n-3)/(n-1)},
 \qquad -1<s<1.
\]
For $n=3$, $Q$ is constant.
If $n\geq4$, then $u\mapsto u^{-(n-3)/(n-1)}$ is strictly
decreasing and convex on $(0,\infty)$. Thus, by the strict
concavity of $\cS_n$ in Lemma~\ref{itm:profile-properties-i},
we have, for $0<s<1-|a|$,
\[
 Q(a)<\frac{n-1}{\kappa_n}
 \left(\frac{\cS_n(a+s)+\cS_n(a-s)}
 {8\kappa_n}\right)^{-(n-3)/(n-1)}
 \leq\frac{Q(a+s)+Q(a-s)}2.
\]
For $0\leq s\leq1-|a|$, let
\[
 R(s)=2\cS_n(a)-\cS_n(a+s)-\cS_n(a-s)-Q(a)s^2.
\]
Then $R(0)=R'(0)=0$ and
$R''(s)=Q(a+s)+Q(a-s)-2Q(a)$ for $0<s<1-|a|$.
Hence $R\equiv0$ for $n=3$.
For $n\geq4$, $R''(s)>0$ on $(0,1-|a|)$, and hence
$R'(s)>R'(0)=0$. Thus $R$ is strictly increasing
on $[0,1-|a|]$ and $R(t)>R(0)=0$ for
$0<t\leq1-|a|$. As $Q(a)t^2=C_n(a)m^2$,
this proves \eqref{eq:quadratic-stability}
and its equality case.

It remains to prove the sharpness of the constant and the exponent.
Fix $a\in(-1,1)$ and $e\in\Sn$. For $0<t<1-|a|$, let
\[
 f_t=F_{a+t,e}+F_{a-t,e}-F_{a,e},\qquad h_t=\Ph[f_t].
\]
Write $C_b=C(e,\gamma_n(b))$ for $-1<b<1$.
By \eqref{eq:gamma-def},
\[
 C_{a-t}\subset C_a\subset C_{a+t},\qquad
 \sigma(C_a\setminus C_{a-t})
 =\sigma(C_{a+t}\setminus C_a)=\frac t2.
\]
By \eqref{eq:cap-sign}, $f_t$ is obtained from $F_{a,e}$
by changing its sign on these two sets
(see also the proof of
\cite[Proposition~26]{MazariRuizBalet2022}). Hence $|f_t|=1$,
$h_t(0)=a$ and
\[
 m_t:=\|f_t-F_{a,e}\|_{L^1(\Sn)}
 =2\sigma(C_{a+t}\setminus C_{a-t})=2t.
\]
By the proof of Proposition~\ref{prop:origin-sharp},
$\nabla\Ph[F_{b,e}](0)=\cS_n(b)e$. It follows that
\[
 \nabla h_t(0)=\bigl(\cS_n(a+t)+\cS_n(a-t)-\cS_n(a)\bigr)e.
\]
The coefficient of $e$ tends to $\cS_n(a)>0$ as $t\to0^+$.
Thus $\nabla h_t(0)/|\nabla h_t(0)|=e$ for all sufficiently
small $t>0$. Let $D_t=\cS_n(a)-|\nabla h_t(0)|$.
By Taylor's formula at $a$, we have
\begin{equation}\label{eq:stability-band-asymptotic}
 \lim_{t\to0^+}\frac{D_t}{m_t^2}
 =\lim_{t\to0^+}
 \frac{2\cS_n(a)-\cS_n(a+t)-\cS_n(a-t)}{4t^2}
 =-\frac{\cS_n''(a)}4=C_n(a).
\end{equation}
Thus $C_n(a)$ cannot be increased. For $\beta<2$,
$D_t/m_t^\beta\sim C_n(a)m_t^{2-\beta}\to0$ as $t\to0^+$,
so the exponent $2$ cannot be decreased.

Moreover, by \eqref{eq:gamma-def} and $A_n(\pi/2)=1/2$,
we have $\gamma_n(0)=\pi/2$. Thus
$\sin\gamma_n(a)\leq\sin\gamma_n(0)=1$ and
\[
 D\geq C_n(a)m^2\geq C_n(0)m^2
 =\frac{n-1}{4\kappa_n}m^2.
\]
Taking $a=0$ in \eqref{eq:stability-band-asymptotic} shows
that $C_n(0)$ is the sharp constant independent of $a$.
\end{proof}

The next corollary extends the estimate in
Theorem~\ref{thm:full-boundary-stability} from the origin
to an arbitrary point of the unit ball.
\begin{corollary}\label{cor:normalized-stability}
With the assumptions and notation of Proposition \ref{prop:sharp-pointwise},
 suppose that $x\in\Bn$ and $\nabla h(x)\neq0$. Let
\[
 a_x=h(x),\qquad
 D_x=\cS_n(a_x)-(1-|x|^2)|\nabla h(x)|.
\]
Then
\begin{align}
 \|f_x^*-F_{a_x,e_x}\|_{L^1(\Sn)}
 &=\int_{\Sn}\Ph(x,\eta)
   |f(\eta)-F_{a_x,e_x}(\phi_x(\eta))|\,\dd\sigma(\eta)
   \label{eq:stability-original-boundary-weight}\\
 &\leq  C_n(a_x)^{-1/2}D_x^{1/2}.
 \label{eq:normalized-stability}
\end{align}
For each fixed $x\in\Bn$ and each prescribed value $a_x\in(-1,1)$, the
constant $C_n(a_x)^{-1/2}$ in \eqref{eq:normalized-stability}
is best possible and the exponent
$1/2$ cannot be increased.
\end{corollary}

\begin{proof}
The proof of Proposition \ref{prop:sharp-pointwise} gives
$f_x^*=f\circ\phi_x$ almost everywhere on $\Sn$ and
$\|f_x^*\|_\infty\leq1$. The change of variables
$\xi=\phi_x(\eta)$, together with
$J_{\Sn}\phi_x(\eta)=\Ph(x,\eta)$ and
$\phi_x\circ\phi_x=\mathrm{id}$, proves
\eqref{eq:stability-original-boundary-weight}. Moreover,
$g(0)=h(x)=a_x\in(-1,1)$ and \eqref{eq:gradient-under-phi} gives
$|\nabla g(0)|=(1-|x|^2)|\nabla h(x)|>0$.
Theorem~\ref{thm:full-boundary-stability} applied to $g$ therefore
proves \eqref{eq:normalized-stability}.
Fix $x\in\Bn$ and $a\in(-1,1)$. For $h_t=\Ph[f_t]$ in the
proof of Theorem~\ref{thm:full-boundary-stability}, put
$h=h_t\circ\phi_x$. Then $h(x)=a$ and $h\circ\phi_x=h_t$.
For all sufficiently small $t>0$, we have $e_x=e$,
$f_x^*=f_t$ almost everywhere and $D_x=D_t$.
By \eqref{eq:stability-band-asymptotic},
\[
 \frac{\|f_x^*-F_{a_x,e_x}\|_{L^1(\Sn)}}{D_x^\alpha}
 =\frac{m_t}{D_t^\alpha}
 \sim C_n(a)^{-\alpha}m_t^{1-2\alpha}
 \quad\text{as }t\to0^+.
\]
The limit is $C_n(a)^{-1/2}$ for $\alpha=1/2$ and $+\infty$
for $\alpha>1/2$. This proves both sharpness assertions.
\end{proof}

\section{Extremal functions and Schwarz--Pick type inequalities}
\label{sec:metric-vector}

\subsection{Real-valued functions}
For $a,b\in(-1,1)$, put
\begin{align}
 \lambda_n(a)&=\frac{2}{\cS_n(a)},\label{eq:target-density}\\
 d_n(a,b)&=\left|\int_a^b\lambda_n(t)\dd t\right|.
 \label{eq:target-metric}
\end{align}
To describe $d_n$ and the spherical-cap extremals, we define
\begin{equation}\label{eq:theta-def}
 \Theta_n(s)=2\kappa_n\int_0^s(\sech t)^{n-1}\dd t,
 \qquad s\in\R,
\end{equation}
where $\sech t=1/\cosh t$.
The function $(1+\Theta_n)/2$ coincides with
the function $\varphi_{n,1}$ introduced by Borb\'ely
\cite[Eq.~(2.2)]{Borbely2000}.

In the ball model, a totally geodesic hyperplane $\Pi$ is the
intersection of $\Bn$ with a Euclidean hyperplane through the
origin or with a Euclidean sphere orthogonal to $\Sn$.
We orient $\Pi$ by choosing one of its two sides as positive.
Let $C_\Pi$ denote the open spherical cap on $\Sn$ corresponding
to the positive side. The signed hyperbolic distance $\rho_\Pi(x)$
from $x\in\Bn$ to $\Pi$ is positive on the chosen side, negative
on the other, and zero on $\Pi$.

Let $\mathcal H$ be the class of hyperbolic harmonic functions
$h:\Bn\to(-1,1)$. For each oriented totally geodesic hyperplane
$\Pi$ in $\Bn$, write $C_\Pi=C(e,\alpha)$ and put
$a=2A_n(\alpha)-1$. Then $\alpha=\gamma_n(a)$ by
\eqref{eq:gamma-def}. Define $H_\Pi=\Ph[F_{a,e}]$, where
$F_{a,e}$ is given by \eqref{eq:cap-sign}.

\begin{proposition}\label{thm:hyperplane-model}
Suppose that $h\in\mathcal H$. Then the following statements hold.
\begin{enumerate}[
 label=\textup{(\arabic*)},
 ref=\thetheorem(\arabic*),
 nosep
]
\item\label{itm:optimal-metric-contraction}
The function $\Theta_n$ is an odd increasing diffeomorphism
from $\R$ onto $(-1,1)$, and
\begin{equation}\label{eq:metric-linearized}
 d_n(a,b)=|\Theta_n^{-1}(a)-\Theta_n^{-1}(b)|,
 \qquad a,b\in(-1,1).
\end{equation}
The metric $d_n$ is complete and
\begin{equation}\label{eq:metric-contraction}
 d_n(h(x),h(y))\leq d_h(x,y),\qquad x,y\in\Bn.
\end{equation}

\item\label{itm:hyperplane-model-rigidity}
For each $\Pi$, we have $H_\Pi\in\mathcal H$ and
\begin{equation}\label{eq:cap-hyperplane}
 H_\Pi(x)=\Theta_n(\rho_\Pi(x)),\qquad x\in\Bn.
\end{equation}
Moreover, the following statements are equivalent.
\begin{enumerate}[label=\textup{(\roman*)},nosep]
\item Equality holds in \eqref{eq:main-sharp} at some point of $\Bn$.
\item Equality holds in \eqref{eq:main-sharp} at every point of $\Bn$.
\item $h=H_\Pi$, where $\Pi=\{h=0\}$ is a totally geodesic
hyperplane with positive side $\{h>0\}$.
\end{enumerate}
\item\label{itm:hyperplane-model-two-point}
For $x\neq y$, equality holds in \eqref{eq:metric-contraction}
if and only if $h=H_\Pi$ for some $\Pi$ orthogonal to the
hyperbolic geodesic through $x$ and $y$.

\item\label{itm:maximal-target-metric}
Let $\lambda:(-1,1)\to(0,\infty)$ be continuous. Then
\[
 \left|\int_{h(x)}^{h(y)}\lambda(t)\dd t\right|
 \leq d_h(x,y)
\]
holds for all $h\in\mathcal H$ and all $x,y\in\Bn$ if and only if
$\lambda(t)\leq\lambda_n(t)$ for all $t\in(-1,1)$.
\end{enumerate}
\end{proposition}

\begin{proof}
\textup{(1)} Put $L_n(a)=\log\tan(\gamma_n(a)/2)$ for $a\in(-1,1)$.
By \eqref{eq:gamma-prime}, \eqref{eq:profile-def} and
\eqref{eq:target-density},
\[
 L_n'(a)=\frac{\gamma_n'(a)}{\sin\gamma_n(a)}
 =\frac{1}{2\kappa_n(\sin\gamma_n(a))^{n-1}}
 =\lambda_n(a).
\]
For $t=\log\tan(\theta/2)$, we have $\sech t=\sin\theta$
and $\dd t=\dd\theta/\sin\theta$. Thus, by
\eqref{eq:theta-def}, \eqref{eq:cap-area-function} and
\eqref{eq:gamma-def},
\begin{align*}
 \Theta_n(L_n(a))
 &=2\kappa_n\int_{\pi/2}^{\gamma_n(a)}
   (\sin\theta)^{n-2}\dd\theta\\
 &=2A_n(\gamma_n(a))-2A_n(\pi/2)=a.
\end{align*}
Since $\gamma_n$ maps $(-1,1)$ onto $(0,\pi)$,
$L_n$ maps $(-1,1)$ onto $\R$. Thus
$L_n=\Theta_n^{-1}$. The oddness of $\Theta_n$
follows from \eqref{eq:theta-def}. Since $L_n'=\lambda_n$,
\eqref{eq:target-metric} gives
$d_n(a,b)=|L_n(a)-L_n(b)|$.
Hence $L_n$ is an isometry of $((-1,1),d_n)$ onto $\R$,
and $d_n$ is complete.

Put $F=L_n\circ h$. By the Poisson representation in
Section~1 and \eqref{eq:main-sharp}, we have
\[
 |\nabla F(x)|
 =L_n'(h(x))|\nabla h(x)|
 =\frac{2|\nabla h(x)|}{\cS_n(h(x))}
 \leq\frac{2}{1-|x|^2}.
\]
Let $\beta:[0,1]\to\Bn$ be the hyperbolic geodesic
segment from $x$ to $y$. By \eqref{eq:metric-linearized}
and \eqref{eq:hyperbolic-line-element},
\begin{align*}
 d_n(h(x),h(y))
 &=|F(y)-F(x)|\\
 &\leq\int_0^1|\nabla F(\beta(t))|\,|\beta'(t)|\dd t\\
 &\leq\int_0^1\frac{2|\beta'(t)|}{1-|\beta(t)|^2}\dd t
 =d_h(x,y).
\end{align*}

\textup{(2)} Let $\eta:\R\to\Bn$ be a unit-speed hyperbolic
geodesic orthogonal to $\Pi$ at $p=\eta(0)$ and directed towards
its positive side. Here unit speed means that
$2|\eta'(t)|=1-|\eta(t)|^2$ by \eqref{eq:hyperbolic-line-element}.
The isometry $\phi_p$ takes $p$ to $0$ and maps $\eta$ onto a diameter
orthogonal to the hyperplane $\phi_p(\Pi)$ through $0$.
For $z\in\Pi$, put $y=\phi_p(\eta(t))$ and $v=\phi_p(z)$.
Then $\innerp{y}{v}=0$, so \eqref{eq:bracket-def} and
\eqref{eq:mobius-modulus} give
\[
 |\phi_y(v)|^2
 =\frac{|y|^2+|v|^2}{1+|y|^2|v|^2}
 \geq |y|^2.
\]
By \eqref{eq:hyperbolic-distance},
\[
 d_h(\eta(t),z)=d_h(y,v)\geq d_h(y,0)
 =d_h(\eta(t),p)=|t|.
\]
Since equality holds for $z=p$, we have
$\rho_\Pi(\eta(t))=t$ for all $t\in\R$.

Let $C_\Pi=C(e,\alpha)$ and $a=2A_n(\alpha)-1$.
Since $0<\sigma(C_\Pi)<1$, the positivity of $\Ph$ and
\eqref{eq:poisson-normalization} give $|H_\Pi|<1$.
Thus $H_\Pi\in\mathcal H$ and, by \eqref{eq:cap-sign} and
\eqref{eq:h-origin}, $H_\Pi(0)=2\sigma(C_\Pi)-1=a$.

The equation of $\Pi$ is
\[
 2\innerp{w}{e}=(1+|w|^2)\cos\alpha,\qquad w\in\Bn.
\]
For $\alpha=\pi/2$, this reduces to $\innerp{w}{e}=0$.
Otherwise, completing the square gives
\[
 \left|w-\frac{e}{\cos\alpha}\right|^2=\tan^2\alpha.
\]
This sphere is orthogonal to $\Sn$ since
$1/\cos^2\alpha=1+\tan^2\alpha$.
In either case, by \eqref{eq:spherical-cap-def}, the positive
side of $\Pi$ is given by
\[
 2\innerp{w}{e}>(1+|w|^2)\cos\alpha.
\]

Put $s=L_n(a)$. Since $\alpha=\gamma_n(a)$, we have
$s=\log\tan(\alpha/2)$ and hence
\[
 \tanh(-s)=\frac{1-e^{2s}}{1+e^{2s}}
 =\frac{1-\tan^2(\alpha/2)}{1+\tan^2(\alpha/2)}
 =\cos\alpha.
\]
Consider the diameter $w(t)=\tanh(t/2)e$, $t\in\R$.
By \eqref{eq:hyperbolic-line-element}, $w$ has unit speed, since
\[
 2|w'(t)|=\sech^2(t/2)=1-|w(t)|^2.
\]
Moreover,
\[
 \frac{2\innerp{w(t)}{e}}{1+|w(t)|^2}
 =\frac{2\tanh(t/2)}{1+\tanh^2(t/2)}
 =\tanh t.
\]
Since $\tanh$ is strictly increasing, $w(-s)\in\Pi$ and
$w(t)$ lies on the positive side of $\Pi$ if and only if $t>-s$.

The diameter meets $\Pi$ orthogonally at $w(-s)$.
Indeed, if $\alpha=\pi/2$, then $e$ is normal to $\Pi$.
Otherwise, the center $e/\cos\alpha$ of the sphere lies
on the line $\R e$. By the first paragraph of \textup{(2)},
the distance from $w(t)$ to $\Pi$ is attained at $w(-s)$.
Since $w$ has unit speed,
\[
 |\rho_\Pi(w(t))|=d_h(w(t),w(-s))=|t-(-s)|=|t+s|.
\]
As $\rho_\Pi(w(t))$ and $t+s$ have the same sign, we obtain
\[
 \rho_\Pi(w(t))=t+s,\qquad t\in\R.
\]
Taking $t=0$ and noting that $w(0)=0$, we have
\[
 \rho_\Pi(0)=s=L_n(a)=L_n(H_\Pi(0)).
\]
Fix $x\in\Bn$ and let $\Pi_x=\phi_x(\Pi)$ with positive side
$\phi_x(\{\rho_\Pi>0\})$. Since $\phi_x$ maps spherical caps
onto spherical caps, write $C_{\Pi_x}=\phi_x(C_\Pi)=C(u,\alpha_x)$
with $u\in\Sn$ and $0<\alpha_x<\pi$.
Since $\phi_x$ is an involution, $F_{a,e}\circ\phi_x$ equals
$1$ on $C_{\Pi_x}$ and $-1$ elsewhere on $\Sn$.
Thus, by \eqref{eq:poisson-covariance},
\[
 H_\Pi\circ\phi_x=\Ph[F_{a,e}\circ\phi_x]=H_{\Pi_x},
 \qquad H_\Pi(x)=H_{\Pi_x}(0)=2A_n(\alpha_x)-1.
\]
Since $\phi_x$ is an isometry taking $x$ to $0$, the formula
at the origin gives
\[
 \rho_\Pi(x)=\rho_{\Pi_x}(0)
 =L_n(H_{\Pi_x}(0))=L_n(H_\Pi(x)).
\]
This proves \eqref{eq:cap-hyperplane} since $L_n=\Theta_n^{-1}$.

\textup{(iii)} $\Rightarrow$ \textup{(ii)}.
By \eqref{eq:gamma-def}, $\alpha_x=\gamma_n(H_\Pi(x))$.
Hence $H_\Pi\circ\phi_x=\Ph[F_{H_\Pi(x),u}]$, and
Proposition~\ref{prop:sharp-pointwise} gives
\begin{equation}\label{eq:equality-everywhere}
 (1-|x|^2)|\nabla H_\Pi(x)|
 =\cS_n(H_\Pi(x)),\qquad x\in\Bn.
\end{equation}
The implication \textup{(ii)} $\Rightarrow$ \textup{(i)}
is immediate.

\textup{(i)} $\Rightarrow$ \textup{(iii)}.
Suppose that equality holds in \eqref{eq:main-sharp} at $x\in\Bn$.
By Proposition~\ref{prop:sharp-pointwise},
$h\circ\phi_x=\Ph[F_{h(x),u}]$ for some $u\in\Sn$.
Choose $\Pi$ with $C_\Pi=\phi_x(C(u,\gamma_n(h(x))))$.
Then $C_{\Pi_x}=C(u,\gamma_n(h(x)))$, so
$H_\Pi\circ\phi_x=H_{\Pi_x}=h\circ\phi_x$.
Hence $h=H_\Pi$. Since $\Theta_n$ is strictly increasing and
$\Theta_n(0)=0$, \eqref{eq:cap-hyperplane} gives
$\Pi=\{h=0\}$ with positive side $\{h>0\}$.

\textup{(3)} By \eqref{eq:metric-linearized} and
\eqref{eq:cap-hyperplane},
\begin{equation}\label{eq:hyperplane-two-point}
 d_n(H_\Pi(x),H_\Pi(y))
 =|\rho_\Pi(x)-\rho_\Pi(y)|,\qquad x,y\in\Bn.
\end{equation}
If $h=H_\Pi$ and $x=\eta(s)$, $y=\eta(t)$ with $\eta$ as in
\textup{(2)}, then \eqref{eq:hyperplane-two-point} gives
\[
 d_n(h(x),h(y))=|s-t|=d_h(x,y).
\]

Conversely, suppose that equality holds in
\eqref{eq:metric-contraction} for $x\neq y$.
Put $F=L_n\circ h$ and $r=d_h(x,y)=|F(y)-F(x)|$.
Let $\beta:[0,r]\to\Bn$ be the unit-speed hyperbolic geodesic
from $x$ to $y$. For $0<t<r$, the triangle inequality,
\eqref{eq:metric-linearized} and \eqref{eq:metric-contraction} give
\[
 t=d_h(x,\beta(t))\geq |F(\beta(t))-F(x)|
 \geq r-d_h(\beta(t),y)=r-(r-t)=t.
\]
Hence $|F(\beta(t))-F(x)|=t$. Dividing by $t$ and letting
$t\to0^+$ gives $|(F\circ\beta)'(0)|=1$. By the chain rule
and the identity $|\beta'(0)|=(1-|x|^2)/2$ from
\eqref{eq:hyperbolic-line-element}, we obtain
\[
 1=|\innerp{\nabla F(x)}{\beta'(0)}|
 \leq\frac{1-|x|^2}{2}|\nabla F(x)|
 =\frac{(1-|x|^2)|\nabla h(x)|}{\cS_n(h(x))}\leq1.
\]
Thus equality holds in \eqref{eq:main-sharp} at $x$, and
equality in the Cauchy--Schwarz inequality implies that
$\beta'(0)$ is parallel to $\nabla F(x)$.
By \textup{(2)}, $h=H_\Pi$ and $F=\rho_\Pi$ for some $\Pi$.

Write $C_{\Pi_x}=C(u,\alpha_x)$ as in \textup{(2)}.
The diameter $w(t)=\tanh(t/2)u$ is orthogonal to $\Pi_x$.
Since $\phi_x$ is an isometry, $\eta=\phi_x\circ w$ is a
unit-speed geodesic orthogonal to $\Pi$ with $\eta(0)=x$.
By \textup{(2)},
\[
 F(\eta(t))=\rho_{\Pi_x}(w(t))=\rho_{\Pi_x}(0)+t=F(x)+t.
\]
Differentiating at $t=0$ gives $\innerp{\nabla F(x)}{\eta'(0)}=1$.
Since $|\eta'(0)|=|\beta'(0)|$, equality in the Cauchy--Schwarz
inequality implies that $\eta'(0)$ is also parallel to $\nabla F(x)$.
Thus $\beta'(0)=\pm\eta'(0)$, and $\beta$ lies on $\eta$
by the uniqueness of geodesics.

\textup{(4)} If $\lambda\leq\lambda_n$, the assertion follows
from \eqref{eq:target-metric} and \eqref{eq:metric-contraction}.
To prove the converse, fix $a,b\in(-1,1)$ and
an oriented totally geodesic hyperplane $\Pi$.
For $\eta$ as in \textup{(2)}, put
$x=\eta(L_n(a))$ and $y=\eta(L_n(b))$.
Since $H_\Pi(\eta(t))=\Theta_n(t)$, we have
\[
 H_\Pi(x)=a,\qquad H_\Pi(y)=b,\qquad
 d_h(x,y)=|L_n(a)-L_n(b)|=d_n(a,b).
\]
Together with \eqref{eq:metric-contraction}, this gives
\[
 d_n(a,b)=\min\{d_h(x,y):x,y\in\Bn,\ h\in\mathcal H,\
                        h(x)=a,\ h(y)=b\}.
\]
If $d$ is a metric on $(-1,1)$ such that
$d(h(x),h(y))\leq d_h(x,y)$ for all $h\in\mathcal H$ and
$x,y\in\Bn$, taking the minimum gives $d(a,b)\leq d_n(a,b)$.
Thus $d_n$ is the largest such metric. If the inequality
in \textup{(4)} holds for all $h\in\mathcal H$ and $x,y\in\Bn$,
applying it to $H_\Pi$ at the two points chosen above gives
\[
 \left|\int_a^b\lambda(t)\dd t\right|
 \leq d_n(a,b)=\left|\int_a^b\lambda_n(t)\dd t\right|.
\]
Dividing by $|b-a|$ for $b\neq a$ and letting $b\to a$ gives
$\lambda(a)\leq\lambda_n(a)$ by continuity.
\end{proof}

\medskip
\noindent\textit{Remark.}
The distance inequality \eqref{eq:metric-contraction} is equivalent
to Burgeth's bounds \cite[Eqs.~(4), (5) and Theorem~1]{Burgeth1992}.
Indeed, let $h\in\mathcal H$, $a=h(0)$ and $s=\Theta_n^{-1}(a)$.
For $z=\tanh(r/2)e$, where $e\in\Sn$ and $r\geq0$,
the proof of Proposition~\ref{itm:hyperplane-model-rigidity}
with $t=\pm r$ gives $\Ph[F_{a,\pm e}](z)=\Theta_n(s\pm r)$.
Thus Burgeth's bounds take the form
\[
 \Theta_n(s-r)\leq h(z)\leq\Theta_n(s+r).
\]
By the monotonicity of $\Theta_n$ and \eqref{eq:metric-linearized},
these inequalities are equivalent to
$d_n(h(0),h(z))\leq r=d_h(0,z)$.
Applying this inequality to $h\circ\phi_x$ at $z=\phi_x(y)$
gives \eqref{eq:metric-contraction}.

By \eqref{eq:profile-comparison} and \eqref{eq:target-density},
integration along the real diameter of $\mathbb D$ gives
\begin{equation}\label{eq:metric-comparison}
 d_n(a,b)\geq\frac{1}{n-1}
 \left|\int_a^b\frac{2\dd t}{1-t^2}\right|
 =\frac{1}{n-1}d_{\mathbb D}(a,b),\qquad a,b\in(-1,1),
\end{equation}
with equality for $n=3$ by \eqref{eq:profile-n3} and strict
inequality for $n\geq4$ and $a\neq b$.
Combining \eqref{eq:metric-comparison} with
\eqref{eq:metric-contraction} gives
$d_{\mathbb D}(h(x),h(y))\leq(n-1)d_h(x,y)$,
the distance form of \eqref{eq:known-gradient-bound}.

\subsection{Vector-valued mappings}

Let $H\in C^1(\Bn,\R^m)$. Since $|H|$ need not be
differentiable at the zeros of $H$, we put
\[
 \mathcal M_H(x)=
 \begin{cases}
  \bigl|\nabla(|H|)(x)\bigr|, & \text{if } H(x)\neq0,\\
  \norm{DH(x)}, & \text{if } H(x)=0,
 \end{cases}
 \qquad x\in\Bn.
\]
As an application of Proposition~\ref{prop:sharp-pointwise},
we obtain the following corollary
(cf. the proofs of \cite[Theorems~2.7 and~2.8]
{KhalfallahMateljevicPurtic2022}).
By \eqref{eq:profile-comparison} and \eqref{eq:profile-n3},
the upper bounds below coincide with those in these two
theorems for $n=3$ and are strictly smaller for $n\geq4$.

\begin{corollary}\label{cor:vector-bloch}
Suppose that $n\geq3$ and $m\geq1$ are integers and that
$H:\Bn\to\Bm$ is hyperbolic harmonic.
Then for any $x\in\Bn$, we have
\begin{align}
 (1-|x|^2)\norm{DH(x)}
 &\leq4\kappa_n \label{eq:vector-operator}\\
 \shortintertext{and}
 (1-|x|^2)\mathcal M_H(x)
 &\leq\cS_n(|H(x)|). \label{eq:vector-modulus}
\end{align}
Moreover, for any $x_0\in\Bn$ and $a\in[0,1)$, there is
such a mapping $H$ with $|H(x_0)|=a$ for which equality
holds in \eqref{eq:vector-modulus} at $x_0$.
In particular, the constant $4\kappa_n$ in
\eqref{eq:vector-operator} is sharp.
\end{corollary}

\begin{proof}
Fix $x\in\Bn$. For any $\theta\in\mathbb S^{m-1}$, let
$h_\theta(y)=\innerp{H(y)}{\theta}$, $y\in\Bn$.
Then $h_\theta\in\mathcal H$ and
$\nabla h_\theta(x)=DH(x)^T\theta$.
By \eqref{eq:main-sharp} and \eqref{eq:profile-def}, we have
\[
 (1-|x|^2)|DH(x)^T\theta|
 \leq\cS_n(h_\theta(x))\leq\cS_n(0)=4\kappa_n.
\]
Since $\norm{DH(x)^T}=\norm{DH(x)}$, taking the supremum
over $\theta\in\mathbb S^{m-1}$ gives \eqref{eq:vector-operator}.

If $H(x)=0$, then \eqref{eq:vector-modulus} reduces to
\eqref{eq:vector-operator}. Otherwise, choose
$\theta=H(x)/|H(x)|$. Then
\[
 h_\theta(x)=|H(x)| \quad\text{and}\quad
 \nabla h_\theta(x)=DH(x)^T\frac{H(x)}{|H(x)|}
 =\nabla(|H|)(x).
\]
Hence \eqref{eq:vector-modulus} follows from \eqref{eq:main-sharp}.

For any $x_0\in\Bn$ and $a\in[0,1)$, fix $e\in\Sn$ and put
$h=\Ph[F_{a,e}]\circ\phi_{x_0}$. Then
$h(x_0)=\Ph[F_{a,e}](0)=a$ and, by
Proposition~\ref{prop:sharp-pointwise},
\[
 (1-|x_0|^2)|\nabla h(x_0)|=\cS_n(a).
\]
Let $H=(h,0,\ldots,0)$. Since $|H(x_0)|=a$ and
$\mathcal M_H=\norm{DH}=|\nabla h|$, equality holds in
\eqref{eq:vector-modulus} at $x_0$ and, if $a=0$, also in
\eqref{eq:vector-operator}.
\end{proof}

\section{Green potentials and stability for the
hyperbolic Poisson equation}
\label{sec:green-estimate}

\subsection{Sharp estimates for Green potentials}
\begin{proof}[Proof of Theorem~\ref{thm:green-bloch}]
Applying \cite[Lemmas~5.3, 5.5 and~5.6]
{ChenHuangRasilaWang2018}
to $|\psi|e_1$ and $f e_1$ for each component $f$ of $\psi$,
where $e_1=(1,0,\ldots,0)\in\R^n$,
we obtain the absolute convergence of the integral in
\eqref{eq:green-potential-def}, $V\in C^1(\Bn,\R^m)$ and
\begin{equation}\label{eq:green-differential}
 DV(x)v=\int_{\Bn}
 \innerp{\nabla_1\Gh(x,y)}{v}\psi(y)\dd\tau(y),
 \qquad x\in\Bn,\quad v\in\Sn,
\end{equation}
where $\nabla_1\Gh$ denotes the gradient of $\Gh$ with
respect to its first variable.

Fix $x\in\Bn$ and $v\in\Sn$. Write $x=ru$, where
$r=|x|$ and $u\in\Sn$ is arbitrary if $r=0$.
Put $\delta=1-r^2$.
By \eqref{eq:hyperbolic-distance} and \eqref{eq:green-kernel},
$\Gh$ is invariant under $\phi_x$.
For $y\in\Bn\setminus\{0\}$, differentiating
$\Gh(\phi_x(z),\phi_x(y))=\Gh(z,y)$
with respect to $z$ at $0$ and using
\eqref{eq:mobius-derivatives}, \eqref{eq:mobius-modulus}
and \eqref{eq:green-kernel}, we obtain
\[
 -\delta\nabla_1\Gh(x,\phi_x(y))
 =\nabla_1\Gh(0,y)
 =\frac{(1-|y|^2)^{n-1}}{n|y|^n}\,y.
\]
By \eqref{eq:mobius-delta} and \eqref{eq:mobius-jac},
$\tau$ is invariant under $\phi_x$.
Substituting $y=\phi_x(w)$ in
\eqref{eq:green-differential} and writing $w=\rho\xi$,
we obtain
\[
 \delta DV(x)v
 =-\int_0^1\int_{\Sn}
 \frac{\innerp{\xi}{v}\psi(\phi_x(\rho\xi))}
 {1-\rho^2}\dd\sigma(\xi)\dd\rho,
\]
where we have used
$\dd\tau(w)=n\rho^{n-1}(1-\rho^2)^{-n}
\dd\rho\,\dd\sigma(\xi)$.
It follows from \eqref{eq:source-decay} and
\eqref{eq:mobius-delta} that
\begin{equation}\label{eq:directional-green}
 \delta|DV(x)v|\leq M\delta\int_0^1 I(r\rho)\dd\rho,
\end{equation}
where
\[
 I(s)=\int_{\Sn}\frac{|\innerp{\xi}{v}|}
 {1-2s\innerp{\xi}{u}+s^2}\dd\sigma(\xi),
 \qquad 0\leq s<1.
\]

We claim that $I(s)\leq b_n/(1-s^2)$.
For fixed $s$, put
\[
 A=|\innerp{\xi}{u}|,\qquad B=|\innerp{\xi}{v}|,\qquad
 K(t)=\frac{1+s^2}{(1+s^2)^2-4s^2t^2}.
\]
Replacing $\xi$ by $-\xi$ and taking the average, we obtain
\[
 I(s)=\int_{\Sn}BK(A)\dd\sigma.
\]
Since $K$ is nondecreasing on $[0,1]$, by an orthogonal
transformation interchanging $u$ and $v$, we have
\[
 \int_{\Sn}AK(A)\dd\sigma-I(s)
 =\frac12\int_{\Sn}(A-B)(K(A)-K(B))\dd\sigma
 \geq0.
\]
By spherical coordinates and the substitution
$q=(1-t^2)^{(n-1)/2}$, where $t=|\innerp{\xi}{u}|$,
we obtain
\begin{align*}
 I(s)&\leq\int_{\Sn}AK(A)\dd\sigma\\
 &=2\kappa_n\int_0^1
 \frac{(1+s^2)t(1-t^2)^{(n-3)/2}}
 {(1+s^2)^2-4s^2t^2}\dd t\\
 &=b_n(1+s^2)\int_0^1
 \frac{\dd q}{(1-s^2)^2+4s^2q^{2/(n-1)}}\\
 &\leq\frac{b_n}{1-s^2}.
\end{align*}
The last inequality follows from
$q^{2/(n-1)}\geq q$ for $0\leq q\leq1$ and $n\geq3$,
together with the Cauchy--Schwarz inequality and the identity
\[
 \int_0^1\frac{\dd q}{((1-s^2)^2+4s^2q)^2}
 =\frac{1}{(1-s^4)^2}.
\]
Hence, by \eqref{eq:directional-green},
\[
 (1-|x|^2)|DV(x)v|
 \leq b_nM\int_0^1
 \frac{1-r^2}{1-r^2\rho^2}\dd\rho
 \leq b_nM.
\]
Taking the supremum over all $v\in\Sn$ gives
\eqref{eq:green-pointwise}.

For $x,y\in\Bn$, let $\gamma$ be a hyperbolic geodesic
segment joining $x$ to $y$. By \eqref{eq:green-pointwise}
and \eqref{eq:hyperbolic-line-element}, we have
\[
 |V(x)-V(y)|
 \leq\int_\gamma\norm{DV(z)}|\dd z|
 \leq b_nM\int_\gamma\frac{|\dd z|}{1-|z|^2}
 =\frac{b_nM}{2}d_h(x,y).
\]
This proves \eqref{eq:green-hyp-lip}.

It remains to prove the sharpness of both constants.
Fix $M>0$, $v\in\Sn$ and $\theta\in\mathbb S^{m-1}$.
For each positive integer $j$, put
\[
 \psi_j(y)=M(1-|y|^2)\tanh(j\innerp{y}{v})\theta,
 \qquad V_j=\Gh[\psi_j].
\]
Then $\psi_j\in C(\Bn,\R^m)$ and $\psi_j$ satisfies
\eqref{eq:source-decay}.
By \eqref{eq:green-differential} and the dominated
convergence theorem,
\begin{align*}
 DV_j(0)v
 &=M\theta\int_0^1\int_{\Sn}\innerp{\xi}{v}
 \tanh(j\rho\innerp{\xi}{v})\dd\sigma(\xi)\dd\rho\\
 &\longrightarrow
 M\theta\int_{\Sn}|\innerp{\xi}{v}|\dd\sigma(\xi)
 =Mb_n\theta
\end{align*}
as $j\to\infty$.
Since $|DV_j(0)v|\leq\norm{DV_j(0)}\leq b_nM$, we have
\[
 \lim_{j\to\infty}\frac{\norm{DV_j(0)}}{M}=b_n.
\]
Moreover, since $d_h(0,tv)/t\to2$ as $t\to0^+$,
we obtain
\[
 \lim_{j\to\infty}\lim_{t\to0^+}
 \frac{|V_j(tv)-V_j(0)|}{M d_h(0,tv)}
 =\lim_{j\to\infty}\frac{|DV_j(0)v|}{2M}
 =\frac{b_n}{2}.
\]
Hence neither $b_n$ in \eqref{eq:green-pointwise}
nor $b_n/2$ in \eqref{eq:green-hyp-lip}
can be replaced by a smaller constant.
\end{proof}
\subsection{Solutions of the hyperbolic Poisson equation}

\begin{proof}[Proof of Theorem~\ref{thm:joint}]
Write $S=\cS_{n,M}$, $c=2(n-1)$ and $p=(n-3)/2$.
Putting $v=((s^{-1}-s)/(r^{-1}-r))^{n-1}$, we get
\[
 w(r)=\int_0^1\frac{2\dd v}
 {\sqrt{4+(r^{-1}-r)^2v^{2/(n-1)}}},\qquad
 l(r):=\frac{2r}{1+r^2}\leq w(r)\leq\frac{4r}{(1+r)^2},
\]
where the upper bound is obtained by taking $n=3$.
Put $w(1)=1$ and $\dd\eta=\dd\delta_1+(M/c)\dd r$,
where $\delta_1$ is the unit mass at $1$.
On $X=(0,1]\times\Sn$, put $\dd\mu=w(r)\dd\eta(r)\dd\sigma(\xi)$,
$Z=\innerp{\xi}{e}/w(r)$ and
\[
 q(1,\xi)=\varphi(\xi),\qquad
 q(r,\xi)=-\frac{\psi(r\xi)}{M(1-r^2)},\quad 0<r<1.
\]
Then $\mu(X)=A$ and $\int_X w^{-1}\dd\mu=1+M/c$.
By \eqref{eq:h-origin}, \eqref{eq:green-kernel} and
\eqref{eq:green-differential}, polar coordinates give
\begin{equation}\label{eq:joint-moments}
 u(0)=\int_X q\dd\mu,\qquad
 \nabla u(0)=c\int_X\frac{\xi}{w(r)}q\dd\mu.
\end{equation}

For any nonnegative Borel function $f$, putting
$\innerp{\xi}{e}=w(r)x$ gives
\[
 \int_X f(Z)\dd\mu=\kappa_n\int_\R f(x)R(x)\dd x,\qquad
 R(x)=\int_{|x|w<1}w^2(1-x^2w^2)^p\dd\eta.
\]
Since $R$ is even, $\kappa_n\int_\R R(x)\dd x=A$ and
$R>0$ by $w(0+)=0$, the equation
\begin{equation}\label{eq:joint-lambda}
 b=\int_X\operatorname{sgn}(Z-\lambda_b)\dd\mu
 =-2\kappa_n\int_0^{\lambda_b}R(x)\dd x
\end{equation}
has a unique solution for $|b|<A$. By \eqref{eq:green-kernel},
this is precisely \eqref{eq:joint-parameter}.
Put $Q_b=\operatorname{sgn}(Z-\lambda_b)$ and $Q_{\pm A}=\pm1$.
By \eqref{eq:green-kernel}, \eqref{eq:joint-profile} and
the computation in \eqref{eq:cap-moment},
\[
 S(b)=c\int_X ZQ_b\dd\mu,\qquad m=\int_X|q-Q_a|\dd\mu.
\]
Thus $S$ is continuous on $[-A,A]$ by dominated convergence
and positive on $(-A,A)$.
If $|g|\leq1$ and $\int_Xg\dd\mu=b\in(-A,A)$, then
\[
 S(b)-c\int_X Zg\dd\mu
 =c\int_X(Z-\lambda_b)(Q_b-g)\dd\mu
 =c\int_X|Z-\lambda_b|\,|Q_b-g|\dd\mu\geq0.
\]
Since $\mu\{Z=\lambda_b\}=0$, equality holds if and only if
$g=Q_b$ almost everywhere. For $b=\pm A$, necessarily $g=\pm1$
almost everywhere.

Let $t=m/2$ and $\Phi(s)=2S(a)-S(a+s)-S(a-s)$ for
$0\leq s\leq A-|a|$. As in the proof of
Theorem~\ref{thm:full-boundary-stability}, applying the above estimate
to $\max\{q,Q_a\}$ and $\min\{q,Q_a\}$, whose integrals are
$a+t$ and $a-t$, respectively, gives $t\leq A-|a|$ and
\[
 2S(a)-D=c\int_X Z(q+Q_a)\dd\mu\leq S(a+t)+S(a-t).
\]
Thus $D\geq\Phi(t)$. Since $Q_{a-t}\leq Q_a\leq Q_{a+t}$,
equality holds if and only if
\[
 q=q_t:=Q_{a+t}+Q_{a-t}-Q_a\quad\mu\text{-almost everywhere}.
\]
As $|q_t|=1$ almost everywhere, the continuity of $\psi$ would force
$q$ to be constant on $(0,1)\times\Sn$. This is impossible since
$w(0+)=0$ and $q_t$ changes sign across $Z=\lambda_a$.
Indeed, $q_0=Q_a$, and for $t>0$ both $Q_{a+t}$ and $Q_{a-t}$
are constant near this level.
Thus $m>0$ and $D>\Phi(t)$. Taking $g=q$ in the above comparison
also gives $D>0$.

We next prove \eqref{eq:joint-quadratic}.
For $-A<b<d<A$, integration over $\{\lambda_d<Z<\lambda_b\}$ gives
$c\lambda_d\leq(S(d)-S(b))/(d-b)\leq c\lambda_b$.
Hence $S'(b)=c\lambda_b$ and $S(0)=4\kappa_n+b_nM$.

Put $B=R(0)$. If $n=3$, then $w(r)=4r/(1+r)^2$,
$B=1+(M/4)\int_0^1w^2\dd r=1+M/6$ and $R(x)=B$ for $|x|<1$.
Thus $\lambda_b=-b/B$ and $S(b)=2+M/2-2b^2/B$ for $|b|\leq B$.
For $0<s<A-|a|$, we have
\[
 2s=\int_{\lambda_{a+s}}^{\lambda_{a-s}}R(x)\dd x
 \leq B(\lambda_{a-s}-\lambda_{a+s})=\frac B4\Phi'(s).
\]
Since $R(x)<B$ for $|x|>1$, equality holds if and only if $|a|+s\leq B$.
Integration gives $\Phi(t)\geq4t^2/B$, with equality if and only if
$|a|+t\leq B$.

Suppose now that $n\geq4$. Then $R$ is continuous and strictly
decreasing on $[0,\infty)$. Thus
\[
 F(b):=-S''(b)=\frac{c}{2\kappa_nR(\lambda_b)},\qquad |b|<A.
\]
We claim that $F$ is strictly convex on the interval $\{b:F(b)<2F(a)\}$.
Let $z=|\lambda_a|$ and $f(x)=(1-x^2)^p$ on $[0,1]$.
Since $R\geq Bf$ and $2\kappa_n\int_0^1f(x)\dd x=1$, we have $z<1$.
Integrating $f(z+x)\leq f(z)f(x)$ over $[0,1-z]$ gives
\[
 B(1-f(z))\leq 2\kappa_nB\int_0^z f(x)\dd x\leq |a|<1,
 \qquad R(z)\geq Bf(z)>B-1.
\]
By the bounds for $w$, $I:=\int_0^1w^2\dd r\leq2/3$ and
\begin{align*}
 \int_0^1w^4\dd r&\geq\int_0^1l^4\dd r
 =\frac\pi4-\frac13>\frac{2I}3,\\
 \int_0^1w^2(1-\sqrt{1-w^2})\dd r
 &\geq\int_0^1l^2(1-\sqrt{1-l^2})\dd r
 =\frac{3\pi}4-2>\frac I2.
\end{align*}
Since $p\geq1/2$, the latter gives $R(1)<(B-1)/2<R(z)/2$.

Let $R(x)>R(z)/2$. Then $|x|<1$.
For $p=1/2$, $R''(x)<0$.
For $p\geq1$, let $V=\int_{(0,1]}w^4(1-x^2w^2)^{p-1}\dd\eta$.
By the first integral estimate above,
\[
 R-(1-x^2)V=\frac Mc\int_0^1w^2(1-w^2)(1-x^2w^2)^{p-1}\dd r
 <\frac{B-1}3<\frac{2R}3.
\]
Since $w^2/(1-x^2w^2)\leq1/(1-x^2)$, differentiation gives
$R'=-2pxV$ and $R''\leq-2pV+4p(p-1)x^2V/(1-x^2)$.
Since $(1-x^2)V>R/3$, we obtain
\[
 3(R')^2-RR''\geq 2pRV+4px^2V
 \left(3pV-\frac{(p-1)R}{1-x^2}\right)>0.
\]
Hence, in either case,
\[
 F''(b)=\frac{c(3(R')^2-RR'')}{(2\kappa_n)^3R^5}>0,
 \qquad x=\lambda_b,\quad F(b)<2F(a).
\]
For $0<s<A-|a|$, it follows that $\Phi''(s)=F(a+s)+F(a-s)>2F(a)$
by strict convexity if both arguments belong to the above interval,
and by positivity otherwise. Since $\Phi(0)=\Phi'(0)=0$,
$\Phi(s)-F(a)s^2$ is strictly increasing on $[0,A-|a|]$.
Hence $\Phi(t)>F(a)t^2=C_{n,M}(a)m^2$.

It remains to prove sharpness.
Since $\Phi(t)<D\leq S(a)$, \eqref{eq:joint-admissible} is necessary.
Conversely, fix $e\in\Sn$ and $0<t\leq A-|a|$ satisfying
\eqref{eq:joint-admissible}. By symmetry,
$c\int_X(\xi/w)q_t\dd\mu=(S(a)-\Phi(t))e$.
For $\eps=\pm1$, put $E_\eps=\{\eps(Z-\lambda_a)>0\}$.
Then $\mu(E_\eps)=(A+\eps a)/2$ and
\[
 q_t=Q_{a-\eps t}\ \text{on }E_\eps,\qquad
 \int_{E_\eps}q_t\dd\mu=\eps(\mu(E_\eps)-t).
\]
We approximate $q_t$ while preserving these two integrals.

Put $d=\operatorname{sgn}a$. Set $q_j=d$ on $\{Z=\lambda_a\}$
and on any $E_\eps$ with $t=2\mu(E_\eps)$.
In the latter case $q_t=-\eps=d$ on $E_\eps$, since
\eqref{eq:joint-admissible} excludes $(a,t)=(0,A)$.
Let $\chi\in C^\infty(\R,[0,1])$ vanish on $(-\infty,1]$
and equal $1$ on $[2,\infty)$.
On each remaining $E_\eps$, put $b_\eps=a-\eps t$ and
\[
 v_{j,b}=d+\chi(jr)\chi(j|Z-\lambda_a|)
 \bigl(\tanh(j(Z-\lambda_b))-d\bigr).
\]
For $b$ near $b_\eps\in(-A,A)$, $Q_b=Q_{b_\eps}$ on $E_{-\eps}$.
Hence, by dominated convergence and \eqref{eq:joint-lambda},
\[
 \int_{E_\eps}(v_{j,b}-q_t)\dd\mu
 \longrightarrow\int_X(Q_b-Q_{b_\eps})\dd\mu=b-b_\eps.
\]
By continuity and monotonicity in $b$, the integral on the left
vanishes at some $b_{j,\eps}\to b_\eps$ for all large $j$.
Put $q_j=v_{j,b_{j,\eps}}$ on $E_\eps$.
Then $|q_j|\leq1$, $q_j\to q_t$ almost everywhere and
$q_j$ is smooth in $\Bn$ upon setting $q_j(0)=d$, since it equals
$d$ near the origin and near $\{Z=\lambda_a\}$.
By construction, $\int_Xq_j\dd\mu=a$ and
$\int_X|q_j-Q_a|\dd\mu=2t$.

Let $\varphi_j=q_j(1,\cdot)$, $\psi_j(r\xi)=-M(1-r^2)q_j(r,\xi)$,
$\psi_j(0)=-Md$ and $V_j=\Gh[\psi_j]$.
For $\zeta\in C_c^\infty(\Bn)$, Fubini's theorem and
\cite[Theorem~A]{ChenHuangRasilaWang2018} give
\[
 \int_{\Bn}V_j\Dh\zeta\dd\tau
 =\int_{\Bn}\psi_j\Gh[\Dh\zeta]\dd\tau
 =-\int_{\Bn}\psi_j\zeta\dd\tau.
\]
Here $\Gh[|\psi_j|]$ is locally bounded by Theorem~\ref{thm:green-bloch}.
By symmetry of $\Dh$ with respect to $\tau$ and interior elliptic
regularity, $V_j\in C^\infty(\Bn)$ and $\Dh V_j=-\psi_j$.
Thus $u_j=\Ph[\varphi_j]-V_j$ satisfies $\Dh u_j=\psi_j$ and $u_j(0)=a$.

By \eqref{eq:joint-moments} and dominated convergence,
$\nabla u_j(0)\to(S(a)-\Phi(t))e$.
Since $q_j$ is invariant under rotations fixing $e$ and $S(a)>\Phi(t)$,
the direction of $\nabla u_j(0)$ is $e$ for all large $j$.
Hence $m_j=2t$ and $D_j\to\Phi(t)$.

Finally, \eqref{eq:joint-admissible} holds for all sufficiently small $t>0$ and
\[
 \lim_{t\to0^+}\frac{\Phi(t)}{4t^2}
 =-\frac{S''(a)}4=\frac{n-1}{4\kappa_nR(\lambda_a)}=C_{n,M}(a).
\]
This proves the sharpness of \eqref{eq:joint-gradient} and of
$C_{n,M}(a)$. For $\beta<2$, $\Phi(t)/(2t)^\beta\to0$ as $t\to0^+$,
so the exponent $2$ cannot be decreased.
\end{proof}
\section*{Acknowledgment}
The first author was supported by the Scientific Research
Foundation of Huaqiao University under Grant No.~26BS127.
The second author was supported by the National Natural
Science Foundation of China under Grant No.~12271189.
ChatGPT was used to assist in drafting and checking parts
of the proofs and in editing the manuscript.

\end{document}